\documentclass[11pt,reqno]{amsart}
\usepackage[T1]{fontenc}
\usepackage{lmodern}
\usepackage[letterpaper,margin=1.10in,headheight=14pt]{geometry}
\usepackage{amsmath,amssymb,booktabs}
\usepackage[bookmarksopen=false,colorlinks=true,linkcolor=black,citecolor=black,urlcolor=black]{hyperref}
\hypersetup{pdfauthor={},pdftitle={Sharp fixed-phase decay and diffusion waves for finite-amplitude Becker shocks}}
\allowdisplaybreaks[2]
\numberwithin{equation}{section}
\newtheorem{theorem}{Theorem}[section]
\newtheorem{proposition}[theorem]{Proposition}
\newtheorem{lemma}[theorem]{Lemma}
\newtheorem{corollary}[theorem]{Corollary}
\theoremstyle{remark}
\newtheorem{remark}[theorem]{Remark}
\newcommand{\R}{\mathbb R}
\newcommand{\eps}{\varepsilon}
\newcommand{\ds}{D_s}
\newcommand{\dx}{\partial_x}
\newcommand{\dt}{\partial_t}
\newcommand{\T}{\mathcal T}
\newcommand{\J}{\mathcal J}
\newcommand{\LL}{\mathcal L}
\newcommand{\cE}{\mathcal E}
\newcommand{\cD}{\mathcal D}
\newcommand{\cH}{\mathcal H}
\newcommand{\cK}{\mathcal K}
\newcommand{\Res}{\mathcal R}
\newcommand{\AAa}{\mathsf A}
\newcommand{\BB}{\mathsf B}
\newcommand{\RR}{\mathsf R}
\newcommand{\MM}{\mathsf M}
\newcommand{\HH}{\mathsf H}
\newcommand{\JJ}{\mathsf J}
\newcommand{\Sig}{\Sigma}
\newcommand{\norm}[1]{\|#1\|_2}
\newcommand{\sn}[2]{\|#1\|_{H^{#2}}}
\newcommand{\inorm}[1]{\|#1\|_\infty}
\newcommand{\ip}[2]{\langle #1,#2\rangle}
\newcommand{\tr}{^{\mathsf T}}
\newcommand{\vt}{\vartheta}
\newcommand{\sime}{\asymp}
\newcommand{\dd}{\,dx}
\newcommand{\tu}{\widetilde}
\DeclareMathOperator{\diag}{diag}
\DeclareMathOperator{\sym}{sym}
\DeclareMathOperator{\skw}{skw}
\title[Sharp decay for Becker shocks]{Sharp fixed-phase decay and diffusion waves\\ for finite-amplitude Becker shocks}
\date{}
\makeatletter
\@ifundefined{subjclassname@2020}{%
  \@namedef{subjclassname@2020}{\textup{2020} Mathematics Subject Classification}%
}{}
\makeatother
\newcommand{\Op}{\mathcal P}
\newcommand{\Ho}{H_{\rm out}}
\newcommand{\wi}{\omega_{\rm in}}
\newcommand{\xc}{X}
\newcommand{\Heat}{\mathcal G}

\author[Lin Chang]{Lin Chang}
\address{Handan University, Hebei, China}
\email{changlin23@163.com}
 
\author[GuiQiong Gong]{GuiQiong Gong}
\address{Southwest Jiaotong University, Chengdu 611756, P. R. China.}
\email{ gqgong@swjtu.edu.cn }

\author[Qin Zhao]{Qin Zhao}
\address{Wuhan University of Technology, Wuhan, 430070, China.}
 \email{ qzhao@whut.edu.cn}


\date{}

\begin{document}
\begin{abstract}
We study one-dimensional full Navier--Stokes--Fourier shocks of fixed
finite amplitude near an explicit Becker profile. We assume small
$H^3$ distance from a translate fixed by the initial integrals, small
outgoing masses, and a small $L^2$ primitive after removing these
masses. We prove $O((1+t)^{-1/4})$ decay in $H^3$ and compute the
limit of the distance multiplied by $(1+t)^{1/4}$. It is positive
exactly when an outgoing mass is nonzero. After subtracting the two
outgoing diffusion waves and a multiple of the profile derivative,
the remainder in $H^3$ is $O((1+t)^{-1/2+m})$, where $m$ is the sum
of the absolute outgoing masses. Four convected heat averages of
the initial primitive give the coefficient of the profile derivative.
We recover it by freezing the translation coefficient at the
observation time and testing two corrected primitives at the shock
center. For zero outgoing mass the corrected remainder decays as
$O((1+t)^{-1/2})$, although a single small datum can preclude every
algebraic improvement over the fixed-phase rate $1/4$.
\end{abstract}
\maketitle

\section{Introduction and main result}\label{sec:intro}

A perturbation of a gas-dynamical shock carries three conserved
integrals. Translation accounts for one direction. For a Lax
$1$-shock the two other directions propagate into the right far
field. Even when all the mass is accounted for, a perturbation
initially far from the shock can affect its position at late times.
We compute how this incoming signal and the two outgoing waves
contribute to the distance from a translate fixed at time zero.
The shock amplitude is held fixed throughout.

\subsection{Equations and a family of shocks}
In Lagrangian coordinates on $\R$, write $U=(v,u,E)\tr$ and
\[
 e=E-u^2/2,\qquad b=\gamma-1,\qquad p=be/v,\qquad
 \mathcal O=\{U:v>0,\ e>0\}.
\]
Here $v$ is specific volume, $u$ is velocity and $E$ is total specific
energy. With viscosity one and heat conductivity $\kappa=\gamma R/b$,
where $e=R\theta/b$, the equations are
\begin{equation}\label{pde}
 U_t=\dx\J(U),\qquad \J(U)=B(U)U_x-F(U),
\end{equation}
\[
 F(U)=(-u,p,pu)\tr,\qquad
 B(U)=\frac1v\begin{pmatrix}0&0&0\\0&1&0\\0&-bu&\gamma\end{pmatrix}.
\]
We keep the normalization of Chang, Xu and Zhao \cite{CXZ}. Set $s=-1$,
fix $1<\gamma\le2$, and take
\begin{equation}\label{range}
 |\gamma-2|+|C_B-199/100|<\eps_B .
\end{equation}
For sufficiently small $\eps_B>0$, let
\begin{equation}\label{ends}
 v_\pm=\frac{C_B\mp\sqrt{C_B^2-\gamma-1}}{\gamma+1},\qquad
 L(V)=\frac{2C_B V-1-(\gamma+1)V^2}{2\gamma V}.
\end{equation}
The decreasing solution of
\[
 V'=-VL(V),\qquad V(0)=(v_-+v_+)/2
\]
joins $v_-$ to $v_+$. Choose the velocity origin so that $u_+=0$.
The profile $S$ and its translates are
\begin{equation}\label{profile}
 a=V-v_+,\quad P=\frac{1-bV^2}{2\gamma V},\quad
 S=(V,a,PV/b+a^2/2)\tr,\quad S_\alpha(t,x)=S(x-st-\alpha).
\end{equation}
Put $U_\pm=S(\pm\infty)$ and $\Delta U=U_+-U_-$. The central wave has
$v_-/v_+=(199+\sqrt{9601})/(199-\sqrt{9601})$. Thus the neighborhood
in \eqref{range} consists of finite-amplitude waves bounded away from
zero strength. The smallness threshold for the perturbation may
depend on the chosen wave.

\subsection{The data and the phase}
At $U_+$ put $p_+=p(U_+)$ and $c_+=\sqrt{\gamma p_+/v_+}$. Define
\begin{equation}\label{eig}
 r_2=(1,0,p_+/b)\tr,\qquad r_3=(1,-c_+,-p_+)\tr .
\end{equation}
For $U_0-S\in L^1(\R)\cap H^3(\R)$ determine $\alpha,m_2,m_3$ by
\begin{equation}\label{decomp}
 \int_\R (U_0-S)\dd=-\alpha\Delta U+m_2r_2+m_3r_3,\qquad
 m=|m_2|+|m_3|.
\end{equation}
Indeed, writing $\delta=v_--v_+>0$, the jump relations give
$\Delta U=-\delta(1,1,-p_-)\tr$ with $p_-=p(U_-)$. Consequently
\[
 \det[-\Delta U,r_2,r_3]
 =\delta\left(\frac{\gamma p_+}{b}
       +c_+\left(p_-+\frac{p_+}{b}\right)\right)>0.
\]
The sign in \eqref{decomp} follows from integrating
$S(x-\alpha)-S(x)=-\int_0^\alpha S'(x-y)\,dy$.

For the initial condition it suffices to use one scalar Gaussian
$G_*(x)=e^{-x^2}/\sqrt\pi$. Put
\begin{align}
 Q_0&=U_0-S_\alpha(0),\qquad
 Z_* (x)=\int_{-\infty}^x\left(Q_0(y)-\sum_{j=2,3}
                  m_j r_j G_*(y-\alpha)\right)dy,\label{Zstar}\\
 A_0&=m+\sn{Q_0}3+\norm{Z_*}.\label{small}
\end{align}
The integrand in \eqref{Zstar} has zero integral. Membership of $Z_*$
in $L^2$ is an additional localization hypothesis. We impose no
smallness condition on the $L^1$ norm or on $|\alpha|$.

\begin{theorem}\label{main}
There is an $\eps_B>0$ such that for each profile \eqref{range}--\eqref{profile}
there exist $C>0$ and $0<\eps_0\le 1/16$ with the following
property. If the data satisfy \eqref{decomp}--\eqref{small} and
$A_0\le\eps_0$, then
\eqref{pde} has a unique global strong solution in $\mathcal O$ with
\[
 U-S_\alpha\in C([0,\infty);H^3),\qquad
 \Pi(U-S_\alpha)_x\in L^2_{\rm loc}([0,\infty);H^3),
 \quad \Pi(z_1,z_2,z_3)\tr=(z_2,z_3)\tr .
\]
The ranges of $v$ and $e$ stay bounded away from zero. Write $T=1+t$.
Let $\Theta_j$ be the scalar waves of \eqref{burgers} with the
specific normalization given there, and put
\[
 \Ho=\sum_{j=2,3} r_j\Theta_j,\qquad
 \mathcal M=\left(\sum_{j=2,3}|r_j|^2\norm{\Theta_j(0)}^2\right)^{1/2}.
\]
Then
\begin{align}
 \sn{U(t)-S_\alpha(t)}3 &\le C A_0 T^{-1/4},\label{rate}\\
 \lim_{t\to\infty} T^{1/4}\sn{U(t)-S_\alpha(t)-\Ho(t)}3&=0,\label{little}\\
 \lim_{t\to\infty} T^{1/4}\sn{U(t)-S_\alpha(t)}3
 &=\lim_{t\to\infty} T^{1/4}\norm{U(t)-S_\alpha(t)}
 =\mathcal M .\label{exact}
\end{align}
One has $cm\le\mathcal M\le Cm$. The upper bound \eqref{rate}
and the remainder estimate \eqref{little} hold also in $L^p$ for
$2\le p\le\infty$.
\end{theorem}

\begin{theorem}[Incoming term and sharpness]\label{sharp}
Under the same assumptions, let $\wi(t)$ be the explicit linear
functional of $Z_*$ in \eqref{incoming} with $\alpha$ fixed.
With $m=|m_2|+|m_3|$ as in \eqref{decomp}, for $t\ge1$ we have
\begin{equation}\label{expanded}
 \sn{U(t)-S_\alpha(t)-\Ho(t)-\wi(t) S'(\cdot-st-\alpha)}3
       \le C A_0 T^{-1/2+m}.
\end{equation}
The constant is uniform in the admissible data, including $m=0$.
One has $|\wi(t)|\le C A_0 T^{-1/4}$, and
$T^{1/4}\wi(t)\to0$ for each fixed datum. There are arbitrarily
small data with $m=0$ for which, simultaneously for every $\eta>0$,
\begin{equation}\label{nofaster}
 \limsup_{t\to\infty}T^{1/4+\eta}\norm{U(t)-S_\alpha(t)}=\infty .
\end{equation}
\end{theorem}

\begin{remark}
Since $m\le 1/16$, \eqref{expanded} gives a uniform remainder
$O(A_0T^{-7/16})$. When $m=0$, both outgoing waves vanish and
\[
 \sn{U(t)-S_\alpha(t)-\wi(t)S'(\cdot-st-\alpha)}3
 \le C A_0 T^{-1/2}\qquad(t\ge1).
\]
Even then $T^{1/4}|\wi(t)|$ can tend to zero more slowly than
any positive power of $T^{-1}$ along a sequence of times. The sharpness assertion
concerns the distance to the fixed translate. We make no optimality
claim for the exponent in \eqref{expanded}. For $m>0$ the lower
bound in \eqref{exact} is asymptotic for each datum.
\end{remark}

\begin{remark}\label{exlarge}
The distinction between small primitive and small $L^1$ norm matters
even when $m=0$. Fix a nonconstant $\psi\in C_c^\infty(0,1)$ and a
unit vector $d$. Add to $S$ the derivative of
$\eps n^{-1/2}\sum_{k=1}^n\psi(x-2k)d$. Disjointness of the supports
gives $A_0\le C_\psi\eps$ uniformly in $n$, while the $L^1$ norm of
the perturbation is $\eps\sqrt n\,\|\psi'\|_1$. Conversely, the
derivative of a smooth primitive equal to $\eps$ on a long interval
and cut off smoothly across fixed-width layers at both ends has small $L^1\cap H^3$
norm and a large primitive norm.
\end{remark}

\subsection{Context and contribution}
The integrated energy method for viscous shocks goes back to work
including Matsumura and Nishihara \cite{MN}, Kawashima and Matsumura
\cite{KM}, and Goodman \cite{Goodman}. Liu \cite{Liu} related the
shock translation and strengths of diffusion waves to the conserved
integrals. For related mass corrections and propagation estimates see
Huang and Matsumura \cite{HM} and Liu and Zeng \cite{LZ}. A different
choice of reference is a time-dependent shift, as in the stability
theory of Kang, Vasseur and Wang \cite{KVW}. Chen and Wang \cite{CW}
give a uniform-norm decay result about a weak shock with a moving
shift for small $H^2$ data.

Mascia and Zumbrun \cite{MZ} prove large-amplitude orbital stability
with $L^p$ rates under spectral and structural hypotheses and small
$L^1\cap H^3$ perturbations. The ideal-gas spectral problem has been
studied by Humpherys, Lyng and Zumbrun \cite{HLZ} and, for sufficiently
strong shocks, analytically by Humpherys \cite{Hum}. We use a direct
energy inequality on the explicit family \eqref{range}. The data norm
in \eqref{small}, the prescribed final phase and the common rate for
all $p$ distinguish our conclusion from an orbital estimate with
heat-kernel rates.

Diffusion waves and a decaying correction in the translation direction
already appear in the Green function theory of Raoofi \cite{Ra},
Howard and Raoofi \cite{HR} and Howard, Raoofi and Zumbrun \cite{HRZ}.
In particular, Theorem 1.2 and Corollary 1.5 of the preprint
\cite{HR} include an $O(T^{-1/2})$ fixed-phase $L^2$ remainder
after subtraction of the diffusion waves. Their hypotheses include
spectral stability, small $L^1\cap H^4$ data and pointwise bounds
on the initial perturbation and its derivative. Our data condition
allows distant packets with no prescribed pointwise rate of decay.
The example proving \eqref{nofaster} explains why the distinction is
important even with all three initial integrals equal to zero.

Two inputs are particularly close to the present result. Chang, Xu
and Zhao \cite{CXZ} prove qualitative nonlinear stability for this
Becker family under compatible perturbations. Their matrix multiplier
supplies the coercive linear inequality used below. Xu \cite{Xu}
treats small shocks with general excess mass using a time derivative
of the primitive and corrected diffusion waves. A related moving-frame
derivative occurs in the planar weak-shock problem of Huang and Xu
\cite{HX}. We give the details of the diffusion-wave construction
here so that our argument does not depend on a small-amplitude
estimate from \cite{Xu}.

The low-order energy in Section~\ref{sec:forced} is applied to
the primitive $Z$ and to $Y=(\dt+s\dx)Z$. Adding a physical
gradient estimate supplies a derivative missing from the
matrix dissipation. Section~\ref{sec:waves} constructs the waves
and Section~\ref{sec:nonlin} gives local existence and high-order
damping. The time weights in Section~\ref{sec:time} yield global
bounds with a small loss. This loss arises from estimating the
residual in a global spatial norm before integrating in time.

Section~\ref{sec:space} reduces the stationary flux equation to
two scalar first-order equations. The only undetermined component
of $q=Z_x$ is a multiple of $S'$. To identify its coefficient
$\omega(t)$, we fix the final time $t$ and subtract
$\omega(t)(S-U_\sigma)$ from the primitive on each of the two
end-state backgrounds. Each subtraction solves the homogeneous
linearized equation over the entire time interval. The two corrected
primitives differ at the shock center by exactly $\omega(t)\Delta U$.

In Section~\ref{sec:in} we compute their traces there by adjoint
heat kernels on the four incoming characteristics. On the first
half of the time interval we use integrated dissipation to estimate
the quadratic source. This step avoids a logarithmic loss when
$m=0$. In Section~\ref{sec:limits} we apply the resulting estimate
twice, first to obtain the full rate for $q$ and then to prove
\eqref{expanded}. We conclude with the limits and the construction
of the datum in \eqref{nofaster}.

\subsection{Notation}
All spatial norms are on $\R$. We write $\|\cdot\|_p$ for $L^p$,
$w^{(j)}=\dx^jw$, and use the Euclidean pairing in spatial integrals.
Our norm convention is $\sn fk^2=\sum_{j=0}^k\norm{\dx^j f}^2$.
Set $\ds=\dt+s\dx$. Below, $S,V,a,P,L$ evaluated at $(t,x)$ always
have argument $\xi=x-st-\alpha$. A prime on a profile denotes
differentiation in $\xi$, and a prime on a functional denotes its
time derivative. Constants $c,C>0$ may change from line to line and
depend on the fixed profile. They are independent of $t$ and $\alpha$.

\section{A forced estimate in the shock frame}\label{sec:forced}
\subsection{Profile identities and the linear transform}
The identity $V+P+L=C_B/\gamma$ and
$\gamma e(S)+V^2/2=1/(2b)$ give the integrated momentum and energy
equations. Indeed $a+P-a'/V$ is constant and
\[
 E^s+Pa-\frac{aa'+\gamma e(S)'}{V}
 = e(S)+a^2/2+a(P+L)-VL
 =\gamma e(S)+V^2/2+\text{constant},
\]
where $E^s$ is the third component of $S$. In the last equality
use $a=V-v_+$ and $VP=b e(S)$. Thus $S_\alpha$ solves \eqref{pde}.
At the central parameters $0<v_+<v_-<1$ and
$\gamma p_-/v_-<1<\gamma p_+/v_+$, with positive pressure at both
ends. These strict inequalities persist for small $\eps_B$.
Direct differentiation gives
\begin{equation}\label{ident}
 V'=a'=-VL,\quad e(S)'=V^2L/\gamma,\quad
 P'=(P+bV/\gamma)L,\quad L'=(V/\gamma-P)L .
\end{equation}
The two simple roots of $-VL$ imply exponential convergence at
both ends. In particular $0<L\le Ce^{-c|\xi|}$ and
$|S^{(j)}|+|L^{(j)}|\le C_j L$ for every $j\ge1$.

Let $A=DF$. For a smooth background $D$ in $\mathcal O$, define
\begin{equation}\label{linop}
 C_D z=-A(D)z+DB(D)[z]D_x,\qquad
 \LL_D f=B(D)f_{xx}+C_D f_x .
\end{equation}
Here $DB$ denotes the derivative of the matrix-valued map $B$.
Consider
\begin{equation}\label{forcedpde}
 f_t=\LL_S f+g,\qquad w=f_x,\qquad
 h=\T f=(f_1,\ f_2-f_{1,x}/V,\ b(f_3-af_2)-P f_1)\tr .
\end{equation}
The transform is linear and $[\ds,\T]=0$. It is the derivative at
$S$ of the transformation in \cite{CXZ}. The source in the second
equation is $g_2-g_{1,x}/V$, which will dictate the norm on $g$.

\begin{lemma}\label{transformed}
Put $\Sig=\gamma P+(\gamma^2-1)L$. Then
\begin{equation}\label{heq}
 h_t+\AAa h_x-\BB h_{xx}+\RR h=\T g ,
\end{equation}
where
\begin{align}
 \AAa&=\begin{pmatrix}
 -L/V&-1&0\\
 -bL/V&0&1/V\\
 -L(\gamma^2P-bL+bV)/V&\Sig&0
 \end{pmatrix},\qquad
 \BB=\frac1V\begin{pmatrix}1&0&0\\0&0&0\\-(\gamma^2-1)L&0&\gamma\end{pmatrix},
 \label{transab}\\
 \RR&=\begin{pmatrix}
 0&0&0\\ P'/V&-bL&0\\ P'-\gamma P''/V&-\gamma bL(P+L)&0
 \end{pmatrix}.\label{transr}
\end{align}
\end{lemma}
\begin{proof}
Let $k=b(f_3-af_2)$ and $\ell=k_x+ba'f_2=b(f_{3,x}-af_{2,x})$.
The linearized mass, momentum and energy equations give
\begin{align*}
 f_{1,t}&=f_{2,x}+g_1,\\
 f_{2,t}&=f_{2,xx}/V-a'f_{1,x}/V^2-(\ell-Pf_{1,x})/V+g_2,\\
 k_t&=-bP f_{2,x}-ba'f_2
       +\frac{\gamma}{V}\big(\ell_x-b e(S)' f_{1,x}/V\big)
       +\frac{ba'}{V}f_{2,x}+b(g_3-ag_2).
\end{align*}
For example, the term $-ba'f_2$ comes from $a_t=a'$.
In $h_{2,t}$ the two terms involving $f_{2,xx}$ cancel, as do those
involving $a'f_{1,x}/V^2$ since $V_t=a'$. In $h_{3,t}$ use
$k=h_3+Ph_1$ and $f_2=h_2+h_{1,x}/V$. Before this latter substitution
the coefficients of $f_{2,x}$ and $f_2$ are $-\Sig$ and
$b(-a'+\gamma a''/V)=\gamma bL(P+L)$. Substituting and using
\eqref{ident} gives \eqref{transab}--\eqref{transr}.
\end{proof}

\subsection{The homogeneous input and its forced form}
We use the multiplier of \cite{CXZ}. Appendix~\ref{app:cert} gives
the precise normalization, the associated identity and a rational
verification of the margins. There are smooth bounded matrices
$\HH,\MM$ symmetric and $\JJ$ skew-symmetric, depending only on the
profile, with derivatives bounded by $CL$, such that
\begin{align}
 E_L[h]&=\frac12\int_\R
 \left(h\tr\HH h+h_x\tr\MM h_x-h\tr\JJ h_x\right)\dd
 \sime\sn h1^2,\label{EL}\\
 d_L[h]&=\norm{\sqrt L h}^2+\norm{h_x}^2+
          \norm{h_{1,xx}}^2+\norm{h_{3,xx}}^2 .\label{dL}
\end{align}
The homogeneous equation \eqref{heq} satisfies $E_L'+c d_L\le0$.
There is no control of $h_{2,xx}$ in \eqref{dL}.
On the other hand
\begin{align*}
 w_1&=h_{1,x},\qquad w_2=h_{2,x}+(h_{1,x}/V)_x,\\
 b w_3&=h_{3,x}+P h_{1,x}+P'h_1
       +b\big(a w_2+a'(h_2+h_{1,x}/V)\big).
\end{align*}
As $L^2\le CL$, we obtain
\begin{equation}\label{bridge}
 \norm w^2+\norm{w_{1,x}}^2\le C d_L[h].
\end{equation}

Define the source and dissipation norms
\begin{equation}\label{diss}
 \mathfrak g_j(g)=\sn gj+\sn{g_1}{j+1},\qquad
 \cD[f]=d_L[\T f]+\sn{f_x}1^2+\sn{\Pi f_{xx}}1^2.
\end{equation}
\begin{proposition}[Forced estimate]\label{forced}
There is a quadratic functional $\cE[f]\sime\sn f2^2$ whose
coefficients depend only on $\xi$, such that solutions of
\eqref{forcedpde} satisfy
\begin{equation}\label{forcedest}
 \cE[f]'+c\cD[f]\le
 \left|\int_\R (\T f)\tr\HH\T g\dd\right|+C\mathfrak g_1(g)^2 .
\end{equation}
If $f$ is differentiable in the shock frame with values in $H^2$,
then
\begin{equation}\label{polar}
 |\cE[f]'|\le 2\cE[f]^{1/2}\cE[\ds f]^{1/2}.
\end{equation}
\end{proposition}
\begin{proof}
Writing $G=\T g$, differentiation of \eqref{EL} adds the terms
\[
 \int_\R\left(h\tr\HH G+h_x\tr\MM G_x+
             h_x\tr\JJ G+\tfrac12 h\tr\JJ_xG\right)\dd
\]
to the homogeneous identity. The last two terms use integration by
parts and $\JJ\tr=-\JJ$. Since $|\JJ_x|\le CL$ and
$\sn G1\le C\mathfrak g_1(g)$, the last three terms are bounded by
$\eta d_L+C_\eta\mathfrak g_1(g)^2$ for every $\eta>0$.
We keep the first pairing intact.

Choose $D_0=\diag(1,K,1)$, with $K$ so large that
$z\tr D_0 B(S)z\ge c|\Pi z|^2$. Indeed the numerator after
multiplication by $V$ is $Kz_2^2-ba z_2z_3+\gamma z_3^2$.
For any $w$ write
\[
 e_j(w)=\tfrac12\int_\R (w^{(j)})\tr D_0 w^{(j)}\dd,\qquad
 P_j(w)=\norm{\Pi w^{(j+1)}}^2 .
\]
Differentiate \eqref{forcedpde} in space to get
$w_t=(B(S)w_x+C_Sw+g)_x$. For rows two and three, move the outer
derivative onto the test function. At levels $j=0,1$ the remainders
inside the differentiated flux, apart from $g^{(j)}$, are respectively
$C_Sw$ and $B(S)_x w_x+(C_Sw)_x$. Their norms are bounded by
$C\norm w$ and $C\sn w1$. Test the first equation directly, using
\[
 \big|\ip{w_1^{(j)}}{w_2^{(j+1)}+g_1^{(j+1)}}\big|
 \le \eta P_j(w)+C_\eta\big(\norm{w_1^{(j)}}^2+\mathfrak g_1(g)^2\big).
\]
By \eqref{bridge} and $\sn w1^2\le C(d_L+P_0(w))$ this yields
\begin{align}
 e_0'+cP_0&\le C d_L+C\mathfrak g_1(g)^2,\nonumber\\
 e_1'+cP_1&\le C(d_L+P_0)+C\mathfrak g_1(g)^2. \label{phys01}
\end{align}
Take $\lambda_0>0$ small and then $\lambda_1>0$ small relative to
$\lambda_0$. Adding the inequalities gives \eqref{forcedest} for
\[
 \cE[f]=E_L[\T f]+\lambda_0 e_0(f_x)+\lambda_1 e_1(f_x).
\]
The inverse formulas for $f_2,f_3$ in \eqref{forcedpde} show that
$\norm f\le C(\norm h+\norm{f_x})$. This proves norm equivalence.
After the change $x=\xi+st+\alpha$ the functional is a constant
positive quadratic form on $H^2$. Cauchy--Schwarz for its polarization
gives \eqref{polar}.
\end{proof}

\begin{remark}\label{weak}
The estimate holds on finite time intervals for
$f\in C H^2$, $\Pi f\in L^2 H^3$ and $\mathfrak g_1(g)\in L^2_t$.
Indeed $f_{1,t}=f_{2,x}+g_1\in L^2H^2$. In \eqref{heq},
$h_1,h_3\in L^2H^2$ with time derivatives in $L^2L^2$.
The second row gives $h_{2,t}\in L^2H^1$ because it involves
$h_{1,x},h_{3,x}$ but no $h_{2,x}$. These regularities justify
the derivative of \eqref{EL} by the $H^1,L^2,H^{-1}$ duality
formula applied to spatial derivatives. Spatial approximation in
$H^2\times H^1\times H^2$ gives the integrated identities of the
appendix, after removing $h_{2,xx}$ by parts. The same duality
justifies \eqref{phys01}.
\end{remark}

\section{Removing the outgoing masses}\label{sec:waves}
We give a construction following \cite{Xu}. The estimates needed
here involve four spatial derivatives of the flux residual and two
of its derivative at the fixed speed $s$. In this section only,
write $S$ for $S_\alpha$ also inside sums of waves.
\subsection{Profiles at the right end state}
Let $A_+=A(U_+)$, $B_+=B(U_+)$, $\lambda_2=0$ and
$\lambda_3=c_+$. The left eigenvectors dual to \eqref{eig} are
\[
 \ell_2=(b/\gamma,0,b/(\gamma p_+)),\qquad
 \ell_3=(1/(2\gamma),-1/(2c_+),-b/(2\gamma p_+)).
\]
For $j=2,3$ put
$Q_j=D^2F(U_+)[r_j,r_j]$, $\beta_j=\ell_j B_+r_j$,
$\Gamma_j=\ell_j Q_j$. Evaluation at $u_+=0$ gives
\[
 \beta_2=1/v_+,\qquad \beta_3=\gamma/(2v_+),\qquad
 \Gamma_2=0,\qquad \Gamma_3=-\frac{(\gamma+1)c_+}{2v_+}.
\]
The vectors $d_j,h_j^*$ are uniquely determined by
\begin{align}
 (A_+-\lambda_j I)d_j&=(B_+-\beta_j I)r_j,\qquad \ell_j d_j=0,\nonumber\\
 (A_+-\lambda_j I)h_j^*&=-\tfrac12(Q_j-\Gamma_jr_j),\qquad
       \ell_jh_j^*=0 . \label{corrvec}
\end{align}
Both right sides belong to $\ker\ell_j$, where $A_+-\lambda_j I$
is invertible.

Let $y_j=(x-\alpha-\lambda_j t)/\sqrt T$ and
$G_j=(4\pi\beta_j T)^{-1/2}\exp(-y_j^2/(4\beta_j))$.
Let $\Theta_j$ solve
\begin{equation}\label{burgers}
 (\dt+\lambda_j\dx)\Theta_j+
       \tfrac12\Gamma_j\dx(\Theta_j^2)=\beta_j\Theta_{j,xx},
       \qquad \int_\R\Theta_j\dd=m_j.
\end{equation}
Use $\Theta_2=m_2 G_2$ and, writing $J_j=\int_{-\infty}^xG_j(t,z)\,dz$,
\[
 \Theta_3=-\frac{2\beta_3}{\Gamma_3}\dx\log\left[
  1+\left(e^{-\Gamma_3m_3/(2\beta_3)}-1\right)J_3\right].
\]
The bracket is positive and bounded away from zero for $m$ small.
It solves the convected heat equation, giving \eqref{burgers} upon
differentiation. In particular
$\Theta_j=m_jT^{-1/2}F_j(y_j;m_j)$ with smooth profiles whose
derivatives of any fixed order have uniform Gaussian bounds,
including at $m_j=0$ by continuity. For $1\le p\le\infty$, $k\ge0$,
\begin{equation}\label{thetaest}
 \|\dx^k\Theta_j\|_p+
 T\|(\dt+\lambda_j\dx)\dx^k\Theta_j\|_p
 \le C_{k,p}|m_j|T^{-(1+k)/2+1/(2p)}.
\end{equation}

\subsection{A mass-preserving approximation}
Let $I_j=\int_\R\Theta_j^2\dd=I_j(0)T^{-1/2}$. Define coefficients by
\begin{equation}\label{coeff}
 \sum_{j=2,3}h_j^* I_j=b_s\Delta U+\sum_{j=2,3}b_j r_j .
\end{equation}
By \eqref{decomp} each coefficient and its $l$-th time derivative
are bounded by $C_l m^2 T^{-1/2-l}$ for $l\ge0$. Put
\begin{equation}\label{W}
 \begin{aligned}
 S_b&=S-b_s S',\qquad
 C_j^*=d_j\Theta_{j,x}+h_j^*\Theta_j^2-b_j r_jG_j,\\
 \Psi&=\sum_{j=2,3}(r_j\Theta_j+C_j^*),\qquad W=S_b+\Psi .
 \end{aligned}
\end{equation}
Thus $S_b$ differs from the fixed reference shock by an explicitly
prescribed decaying correction. No phase equation depending on the
unknown solution is used.

\begin{proposition}\label{residual}
For $m$ small, $W$ takes values in a compact subset of $\mathcal O$,
$\int_\R(W-S)\dd=\sum_j m_jr_j$, and
\begin{align}
 \rho:=\|W-S\|_{W^{4,\infty}}&\le CmT^{-1/2},&
 \sn{W-S}3&\le CmT^{-1/4},\label{West}\\
 \|\ds W\|_{W^{2,\infty}}&\le CmT^{-1}. \nonumber
\end{align}
There is a smooth $\Res$ vanishing at both spatial infinities with
\begin{align}
 W_t&=\dx(\J(W)+\Res),\label{Wres}\\
 r(t):=\sn{\Res}4&\le C(m T^{-5/4}+m^2 T^{-1}),&
 \sn{\ds\Res}2&\le CmT^{-7/4} . \label{rest}
\end{align}
For $q_0=U_0-W(0)$ the primitive $Z_0(x)=\int_{-\infty}^x q_0(y)\,dy$
satisfies $\norm{Z_0}+\sn{q_0}3\le C A_0$.
\end{proposition}
\begin{proof}
Throughout this proof the sums are over $j=2,3$. The integral of
$d_j\Theta_{j,x}$ vanishes. Since $\int S'\dd=\Delta U$, \eqref{coeff}
gives the mass identity. Formula \eqref{thetaest} and
$\ds=(\dt+\lambda_j\dx)+(s-\lambda_j)\dx$ give \eqref{West}.
At $t=0$ the difference $W(0)-S(0)-\sum m_jr_j G_*(x-\alpha)$ has
zero integral and is bounded by $Cm e^{-c|x-\alpha|}$. Integrating
from the nearer infinity gives the same bound, with a different
constant, for its primitive. This proves the assertion for the data.

To check the flux, set
\[
 K_j(t,x)=\frac{\int_{-\infty}^x\Theta_{j,x}(t,z)^2\,dz}
                  {\int_\R\Theta_{j,x}^2\dd}
 \quad(m_j\ne0),\qquad K_j=J_j\quad(m_j=0).
\]
Multiplication of \eqref{burgers} by $2\Theta_j$ yields
\begin{align*}
 (\dt+\lambda_j\dx)\Theta_j^2
 &=\dx\left(\beta_j\dx(\Theta_j^2)
      -\tfrac23\Gamma_j\Theta_j^3+I_j' K_j\right),\\
 I_j'&=-2\beta_j\int_\R\Theta_{j,x}^2\dd .
\end{align*}
Writing $\Res=\Res_d+\Res_s+\Res_i+\Res_p$, one obtains the
following exact expressions. For the outgoing waves,
\begin{align}
 \Res_d={}& F(U_++\Psi)-F(U_+)-A_+\Psi
       -\tfrac12\sum Q_j\Theta_j^2
       -(B(U_++\Psi)-B_+)\Psi_x \nonumber\\
 &+\sum\big\{(\beta_j I-B_+)d_j\Theta_{j,xx}
   +\big((\beta_j I-B_+)h_j^*-\tfrac12\Gamma_jd_j\big)\dx(\Theta_j^2)
       \nonumber\\[-2pt]
 &\hspace{35mm} -\tfrac23\Gamma_jh_j^*\Theta_j^3
                    +b_j(B_+-\beta_j I)r_j G_{j,x}\big\}.
 \label{Rd}
\end{align}
In fact the coefficients of $\Theta_{j,x}$ and $\Theta_j^2$
in the integrated defect vanish by \eqref{corrvec}. With
$D=-b_s S'$, the shock and interaction terms are
\begin{align}
 \Res_s={}& F(S+D)-F(S)-A(S)D \nonumber\\
 &-B(S+D)(S'+D_x)+B(S)S'+B(S)D_x+DB(S)[D]S',\label{Rs}\\
 \Res_i={}& F(S_b+\Psi)-F(S_b)-F(U_++\Psi)+F(U_+) \nonumber\\
 &-(B(S_b+\Psi)-B(S_b))S_b'
   -(B(S_b+\Psi)-B(U_++\Psi))\Psi_x .\label{Ri}
\end{align}
Here $S_b'$ denotes the spatial derivative. The linear terms in $D$
cancel against the transport term by differentiating the integrated
profile equation. The last flux is
\begin{equation}\label{Rp}
 \Res_p=\sum h_j^* I_j'K_j-b_s'(S-U_-)-\sum b_j'r_j J_j .
\end{equation}
Differentiating these four expressions in $x$ verifies \eqref{Wres}.
In particular the signs in \eqref{Rp} follow by differentiating
the time-dependent coefficients in \eqref{W}. Equation \eqref{coeff}
makes the limit at $+\infty$ zero.

We detail the bounds since differentiating the residual in the
shock frame incurs a loss on the outgoing waves. In \eqref{Rd},
$C_j^*$ and its $k$-th derivatives are bounded pointwise by
$C_k mT^{-1-k/2}e^{-c y_j^2}$. The Taylor remainder after the
subtraction of the quadratic terms consists of terms bounded by
cubic products, $\Theta_j C_j^*$, products of two corrections,
and products at different speeds. The viscous remainder contains
$\Psi\Psi_x$ with smooth bounded coefficients. Products at different
speeds are exponentially small in every fixed Sobolev norm by
completing the square. All single-speed terms, including those on
the last two lines of \eqref{Rd}, are bounded by
$CmT^{-3/2}e^{-cy_j^2}$ before spatial differentiation. Each spatial
derivative gains $T^{-1/2}$ and $\ds$ gains at least $T^{-1/2}$.
These assertions for smooth Taylor remainders follow by using their
integral forms and the product rule. Taking $L^2$ norms costs
$T^{1/4}$. Hence
\[
 \sn{\Res_d}4\le CmT^{-5/4},\qquad
 \sn{\ds\Res_d}2\le CmT^{-7/4}.
\]
Every term of \eqref{Rs} is at least quadratic in $b_s$, and
$\ds$ differentiates just this parameter. Thus the corresponding
bounds are $Cm^4 T^{-1}$ and $Cm^4 T^{-2}$. Split $\R$ at
$x=\alpha+st/2$. On the left, $\Psi$ and its derivatives are
exponentially small in $L^2$ and $L^\infty$. On the right,
$S_b-U_+$ and its derivatives are exponentially small in $L^\infty$.
The product rule in \eqref{Ri} gives $Cme^{-ct}$ for both norms.

It remains to estimate the part of the flux that can extend over a
region of length comparable to $T$. Put
$H_s=(V-v_-)/(v_+-v_-)$ and $V_\ell=S-U_--H_s\Delta U$.
Then $V_\ell$ and its derivatives are exponentially localized.
By \eqref{coeff},
\[
 \Res_p=\sum\big\{h_j^* I_j'(K_j-H_s)
              -b_j'r_j(J_j-H_s)\big\}-b_s'V_\ell .
\]
For $\Phi=K_j$ or $J_j$, the difference $\Phi-H_s$ is bounded
by one between the two centers. On the exterior its squared integral
is $O(1+\sqrt T)$ by the exponential and Gaussian tails. Its first
four spatial derivatives are bounded in $L^2$. Hence
$\sn{\Phi-H_s}4\le C T^{1/2}$. The normalization of $K_j$ is uniform
as $m_j\to0$ because $\|F_j'(\cdot\,;m_j)\|_2$ tends to the nonzero
norm of the derivative of a Gaussian. For $\Phi=\phi(y_j)$,
\[
 \ds\Phi=\phi'(y_j)\left((s-\lambda_j)T^{-1/2}-y_j/(2T)\right),
 \qquad \sn{\ds\Phi}2\le CT^{-1/4}.
\]
Since $\ds H_s=\ds V_\ell=0$, this gives
$\sn{\Res_p}4\le Cm^2T^{-1}$ and
$\sn{\ds\Res_p}2\le Cm^2(T^{-2}+T^{-7/4})$, proving \eqref{rest}.
\end{proof}

\begin{lemma}[Spatial distribution of the residual]\label{rrspace}
For some $K_0,c,C>0$ depending only on the wave and for
$\xi=x-st-\alpha$,
\begin{align}
 |W-S|+|(W-S)_x|&\le CmT^{-1/2}\left(e^{-c|\xi|}
                    +\sum_{j=2,3}e^{-c y_j^2}\right),\label{wloc}\\
 |\Res|&\le Cm\left(e^{-c|\xi|}
                 +T^{-3/2}\mathbf 1_{\{|\xi|\le K_0 T\}}\right).\label{rloc}
\end{align}
\end{lemma}
\begin{proof}
In \eqref{W} the shock correction and its first derivative are
bounded by $Cm^2T^{-1/2}e^{-c|\xi|}$ by \eqref{coeff}. The other
terms satisfy the indicated Gaussian bounds by the formulas
preceding \eqref{thetaest}. This proves \eqref{wloc}. For the second
estimate, the
pointwise estimates leading to \eqref{rest} bound $\Res_d$ by
$CmT^{-3/2}\sum e^{-c y_j^2}$, since mixed products are bounded
by Gaussians with a smaller exponent. The term $\Res_s$ is
exponentially localized in $\xi$. For $\Res_i$ use the exponential
convergence of $S_b$ at $+\infty$ when $\xi\ge0$. For $\xi<0$,
$|x-\alpha-\lambda_j t|=|\xi|+(\lambda_j-s)t$, so the Gaussians
are bounded by $Ce^{-c|\xi|}$. In $\Res_p$ all coefficients
are bounded by $Cm^2 T^{-3/2}$. Use the differences from $H_s$
displayed above. For $|\xi|>K_0 T$ with
$K_0>2\max_j(\lambda_j-s)+2$, one has $y_j^2\ge c|\xi|$ and
all the cumulative functions tend to the same endpoint on each
side, with exponentially small errors. This proves \eqref{rloc}.
\end{proof}

\section{The nonlinear perturbation and high derivatives}\label{sec:nonlin}
\subsection{Local solutions}
\begin{lemma}\label{local}
If $U_0-S_\alpha(0)\in H^3$ and $U_0$ takes values in a compact
subset of $\mathcal O$, there is a unique solution of \eqref{pde}
in the regularity class of Theorem~\ref{main} on a nontrivial time
interval. It continues while the $H^3$ norm of $U-S_\alpha$ stays
bounded and the state stays in a compact subset of $\mathcal O$.
\end{lemma}
\begin{proof}
Here are details for the partially parabolic system. Set $z=U-S_\alpha$
and denote the Fourier projection onto $|\zeta|\le n$ by $J_n$.
Solve the ordinary differential equation in the band-limited subspace
\[
 z_{n,t}=J_n\dx\big(\J(S_\alpha+z_n)-\J(S_\alpha)\big),
 \qquad z_n(0)=J_n z(0).
\]
On an $H^3$ ball and a compact state set in $\mathcal O$ the projected
right hand side is locally Lipschitz for fixed $n$. Choose the ball and
state set with a strict margin around the initial norm and range,
using uniform convergence of $J_nz(0)$ for large $n$.
Use the constant diagonal form $D_0$ of Proposition~\ref{forced}
with $K$ enlarged for the compact state set, so the projections drop
out. For $0\le j\le3$ test the last two equations at order $j$
after one integration by parts. The principal part is bounded below
by $c P_j(z_n)$. With $D=S_\alpha+z_n$ the remaining fluxes are
\[
 [\dx^j,B(D)]z_{n,x}+
 \dx^j\big((B(D)-B(S_\alpha))S_\alpha'-F(D)+F(S_\alpha)\big).
\]
Their $L^2$ norms are bounded by $C_M\sn{z_n}3$ on the ball of
radius $M$, by the product rule and $H^1\subset L^\infty$.
The first equation is $z_{n,1,t}=z_{n,2,x}$, so its contribution
is absorbed by a small multiple of $P_j$ and $C\sn{z_n}3^2$.
Consequently
\[
 \frac{d}{dt}\sum_{j=0}^3 e_j(z_n)+c\sn{\Pi z_{n,x}}3^2
 \le C_M\sn{z_n}3^2 .
\]
The flux also bounds $z_{n,t}$ in $L^2_t H^2_x$. The resulting
$O(t^{1/2})$ variation in $H^2$, together with the bounded speed
of the background in $L^\infty$, preserves the state margin on a
uniform interval. Choosing the ball in the equivalent diagonal norm
closes the norm bound on this interval.

Local compactness in $C_tH^2_x$ on bounded spatial intervals gives
a limit by a diagonal subsequence. In weak tests $J_n$ acts on the
test function and converges strongly there. Weak lower semicontinuity
retains the global bounds. The last two components belong to
$L^2H^4$ with time derivative in $L^2H^2$, hence to $CH^3$ by
Hilbert space interpolation in time. The first component has time
derivative in $L^2H^3$. The initial trace follows from local convergence.
For the difference of two solutions the order-zero test has lower
fluxes bounded by the $L^2$ difference times a constant depending
on their $W^{1,\infty}$ norms. This proves uniqueness by Gronwall's
inequality. Restarting the construction gives the stated continuation
criterion.
\end{proof}

\subsection{The primitive equation}
Write $q=U-W$ and define $Z$ by
\begin{equation}\label{primitive}
 Z_t=\J(U)-\J(W)-\Res,\qquad Z(0)=Z_0 .
\end{equation}
This definition makes sense in $H^2$ on the local interval.
Equations \eqref{pde} and \eqref{Wres} give $Z_x=q$ in distributions,
so $Z\in C H^4$. No propagation of $L^1$ is required. We abbreviate
$S_\alpha$ by $S$ in coefficients. Then
\begin{align}
 Z_t&=\LL_S Z+g,\qquad g=(\LL_W-\LL_S)Z+N-\Res,\label{zeq}\\
 N&=-F(U)+F(W)+A(W)q+(B(U)-B(W))q_x\nonumber\\
   &\quad +(B(U)-B(W)-DB(W)[q])W_x .\label{nonlin}
\end{align}
The first row of the convective flux is linear, and the first row
and column of $B$ are zero. In particular
\begin{equation}\label{npoint}
 g_1=-\Res_1,\qquad N_1=0,\qquad
 |N|\le C|q|(|q|+|\Pi q_x|).
\end{equation}
On any interval where $\sn q3+\rho\le\eps\le1$ is sufficiently small,
\begin{equation}\label{sourcek}
 \mathfrak g_k(g)\le
 C\eps\big(\sn qk+\sn{\Pi q_x}k\big)+Cr,\qquad k=1,2,3 .
\end{equation}
Indeed the coefficient differences at $W$ and $S$ in
\eqref{linop} are $O(\rho)$ in $W^{k,\infty}$ for $k\le3$, and
the only term involving $q_x$ in \eqref{nonlin} is
$(B(U)-B(W))\Pi\tr\Pi q_x$. The product estimate
\[
 \sn{fg}k\le C_k\big(\inorm f\sn gk+\inorm g\sn fk\big)
\]
and the integral Taylor formula, with bounded derivatives of $W$,
give \eqref{sourcek}. The factor $\inorm{\Pi q_x}$ is small by the
assumed $H^3$ bound. The first component costs one extra derivative
only on the residual.

\subsection{An independent damping estimate}
\begin{lemma}\label{high}
For $\eps$ sufficiently small there is an energy
$\cH\sime\sn q3^2$ such that, with
$\cK=\sn q3^2+\sn{\Pi q_x}3^2$,
\begin{equation}\label{damping}
 \cH'+c\cK\le C\sn q1^2+Cr^2 .
\end{equation}
\end{lemma}
\begin{proof}
Write $P_j=P_j(q)$, and let $p_j$ be the sum of the last two
components of $e_j(q)$. Testing $q_t=(B(S)q_x+C_Sq+g)_x$ as
in \eqref{phys01} gives
\begin{equation}\label{par}
 p_j'+c P_j\le C\sn qj^2+C\sn gj^2,\qquad 0\le j\le3 .
\end{equation}
For $j=0$ use the $L^2$ bound from \eqref{sourcek} at $k=1$.
For $j\ge1$ the commutator is a sum of bounded profile derivatives
times derivatives of $\Pi q$ of order at most $j$.

Set $d=P/V-a'/V^2$, $u_k=q_1^{(k)}$, and, for $k=2,3$, put
\[
 X_k=\int_\R\left(\frac{u_k^2}{2V}-q_2^{(k-1)}u_k\right)\dd.
\]
The momentum flux in the equation for $q$ equals
$q_{2,x}/V+dq_1+b(aq_2-q_3)/V+g_2$. Its $k$-th derivative is
$q_2^{(k+1)}/V+du_k+R_k+g_2^{(k)}$, where
\[
 R_k=[\dx^k,V^{-1}]q_{2,x}+[\dx^k,d]q_1+
        b\dx^k\big((a q_2-q_3)/V\big),\qquad
 \norm{R_k}\le C(\sn q{k-1}+\sqrt{P_{k-1}}).
\]
Use $q_2^{(k+1)}=u_{k,t}-g_1^{(k+1)}$ and $V_t=a'$ to obtain
\begin{align}
 X_k'+\int_\R\left(\frac P V-\frac{a'}{2V^2}\right)u_k^2\dd
 &=\ip{q_2^{(k)}}{q_2^{(k)}+g_1^{(k)}}
   +\ip{u_k}{g_1^{(k+1)}/V-R_k-g_2^{(k)}} . \label{cross}
\end{align}
The first pairing on the right follows from integrating
$-\ip{q_2^{(k-1)}}{u_{k,t}}$ by parts. The coefficient on the left
has a positive lower bound since $a'<0$ and $P>0$. Hence
\begin{equation}\label{dens}
 X_k'+c\norm{u_k}^2\le
 C(\sn q{k-1}^2+P_{k-1}+\mathfrak g_k(g)^2).
\end{equation}
The identity is valid at $k=3$ by the local regularity in
Lemma~\ref{local} and $g_1=-\Res_1$. In particular
$q_2^{(4)}\in L^2_t L^2_x$.

Combine \eqref{par} and \eqref{dens} in the order
$p_0,p_1,X_2,p_2,X_3,p_3$.
At each step choose the next positive coefficient small enough to
retain at least half of the preceding dissipation and endpoint
lower bounds. This works since
$X_k\ge c\norm{u_k}^2-Cp_{k-1}$ and
$\sn qk^2=\sn q{k-1}^2+\norm{u_k}^2+P_{k-1}$ for $k=2,3$.
Add $\norm{q_1}^2+\norm{q_{1,x}}^2$ to the energy with a small
positive coefficient. Their derivative is bounded above by
$C(\sn q1^2+P_1+\mathfrak g_1(g)^2)$ by the mass equation.
The sum is now equivalent to $\sn q3^2$, including both low
volume norms. Add a multiple of $\sn q1^2$ to both sides to
complete $\cK$. By \eqref{sourcek} the source squares cost at
most $C\eps^2\cK+Cr^2$. Choose $\eps$ after the weights to
absorb this term.
\end{proof}

We record the intermediate linear estimate in this proof. If
\[
 u_t=(B(S)u_x+C_Su+d)_x+F_0 ,
\]
where $u$ is a three-component perturbation, the same quadratic
forms $\cH[u],\cK[u]$ satisfy
\begin{equation}\label{dampraw}
 \cH[u]'+c\cK[u]\le
 C\left(\sn u1^2+\mathfrak g_3(d)^2+\sn{F_0}3^2\right).
\end{equation}
Indeed, before using \eqref{sourcek} the source terms from $d$
already have the indicated bound. The contribution of $F_0$ to
the derivative of the quadratic form is at most
$C\sn u3\sn{F_0}3$, which is absorbed by Young's inequality.
Here $\cK[u]=\sn u3^2+\sn{\Pi u_x}3^2$.

\section{Global estimates with a small loss}\label{sec:time}
Set $\vt=m\le 1/16$, reducing the data threshold as needed.
Write $E_f=\cE[f]$, $D_f=\cD[f]$ and $Y=\ds Z$. All constants in
this section are independent of the upper endpoint of the local
interval. Temporarily assume
\begin{equation}\label{boot}
 \inorm{\T Z}+\sn q3+\rho\le\eps,\qquad
 \sn q3^2\le M A_0^2 T^{-1/2+\vt},
\end{equation}
where $M\ge1$ will be fixed and $\eps$ is small in terms of the
profile. The data estimates of Proposition~\ref{residual} ensure
these bounds initially, strictly for positive $A_0$ by choosing
$M$ large and $A_0$ small. The case $A_0=0$ is the exact shock.

\subsection{A pointwise low-order inequality}
For any $f$ put $G_f=(\LL_W-\LL_S)f$. Since $(G_f)_1=0$, we have
\begin{align}
 \mathfrak g_1(G_f)&\le C\rho D_f^{1/2},\nonumber\\
 \left|\int_\R(\T f)\tr\HH\T G_f\dd\right|
 &\le C\rho E_f^{1/2}D_f^{1/2}
 \le\eta D_f+C_\eta m^2 T^{-1}E_f. \label{diff}
\end{align}
In the first inequality the highest derivative is $\Pi f_{xxx}$.
For $N$ in \eqref{nonlin}, $\T N=(0,N_2,b(N_3-aN_2))\tr$.
It follows from \eqref{npoint} that
\[
 \left|\int_\R(\T Z)\tr\HH\T N\dd\right|
 \le C\inorm{\T Z}\big(\norm q^2+\norm q\norm{\Pi q_x}\big)
 \le C\eps D_Z .
\]
Also $\|\T\Res\|_2\le Cr$. Apply \eqref{forcedest} to $Z$,
using \eqref{sourcek} at $k=1$ and
$\sn q1^2+\sn{\Pi q_x}1^2\le D_Z$. Absorption gives the
separate inequality
\begin{equation}\label{low}
 E_Z'+cD_Z\le C m^2 T^{-1}E_Z+Cr E_Z^{1/2}+Cr^2 .
\end{equation}
In particular when $m=0$ one has $E_Z'+cD_Z\le0$ before any
addition of $\cH$. This fact will be used at a single time.

For integral estimates add a small multiple of \eqref{damping}
to \eqref{low}. Write $E=E_Z+\lambda\cH$, choosing $\lambda$
so that $C\lambda\sn q1^2$ is absorbed by $cD_Z/2$. Then
\[
 E'+c(D_Z+\cK)\le Cm^2 T^{-1}E+CrE^{1/2}+Cr^2.
\]
Set $\vt=m$ and reduce the data threshold so that $\vt\le1/16$
and $Cm^2\le\vt/2$. Multiply by $T^{-\vt}$. When $m>0$,
\begin{equation}\label{intres}
 \int_0^\infty T^{-\vt/2}r\,dt\le C(m+m^2/\vt)\le Cm,\qquad
 \int_0^\infty T^{-\vt}r^2\,dt\le Cm^2
\end{equation}
by \eqref{rest}. When $m=0$, $r=0$ and the weight is one.
After integration the mixed term costs at most
$Cm\sup_{\tau\le t}((1+\tau)^{-\vt}E(\tau))^{1/2}$. Young's
inequality and the initial bounds give
\begin{equation}\label{weighted}
 \sup_{0\le\tau\le t}(1+\tau)^{-\vt}(E_Z+\cH)(\tau)
 +\int_0^t(1+\tau)^{-\vt}(D_Z+\cK)(\tau)\,d\tau
 \le C A_0^2 .
\end{equation}
The term $m^2 T^{-1}$ in the residual norm is the reason for
introducing a weight in \eqref{intres}.

\subsection{A second application of the multiplier}
From \eqref{primitive},
\begin{equation}\label{Yflux}
 Y=\J(U)-\J(W)-\Res+s q,\qquad
 \ds U=Y_x+\ds W .
\end{equation}
Commuting the constant-speed derivative with $\dx$ gives
\begin{align}
 Y_t&=\LL_U Y+F_s,\label{Yeq}\\
 F_s&=(B(U)-B(W))\dx\ds W-(A(U)-A(W))\ds W\nonumber\\
 &\quad +(DB(U)-DB(W))[\ds W]W_x+DB(U)[\ds W]q_x-\ds\Res .
 \label{Fs}
\end{align}
In particular $F_s=0$ for $m=0$. Only $-\ds\Res_1$ appears in
the first component of $F_s$. From \eqref{West}, \eqref{rest}
and the product rule,
\begin{align}
 f_s:=\mathfrak g_1(F_s)&\le CmT^{-1}\sn q2+CmT^{-7/4},\label{forceY}\\
 E_Y&\le C\big(\sn q2^2+\sn{\Pi q_x}2^2+r^2\big)
       \le C(\cK+r^2),\qquad E_Y(0)\le C A_0^2 .\label{boundY}
\end{align}
The first estimate only needs $\ds W\in W^{2,\infty}$ and the
second follows from \eqref{Yflux}. Thus
\begin{equation}\label{Yint}
 \int_0^t\big(T^{-\vt} E_Y+T^{2-\vt}f_s^2\big)\,d\tau
 \le C A_0^2 ,
\end{equation}
where $T$ in time integrals denotes $1+\tau$. In particular the
square of the last term in \eqref{forceY}, multiplied by $T^2$,
is bounded by $Cm^2 T^{-3/2}$.

Next put $G=(\LL_U-\LL_W)Y$. The following two distinct bounds
hold for this term.
\begin{equation}\label{Ynon}
 \|G\|_1\le C\sn q1 D_Y^{1/2},\qquad
 \mathfrak g_1(G)\le C\sn q2 D_Y^{1/2}.
\end{equation}
In fact $G_1=0$ and
\[
 G=(B(U)-B(W))Y_{xx}-(A(U)-A(W))Y_x
   +(DB(U)-DB(W))[Y_x]W_x+DB(U)[Y_x]q_x .
\]
The pointwise bound is
$C((|q|+|\Pi q_x|)|Y_x|+|q||\Pi Y_{xx}|)$, proving the
$L^1$ estimate. In $G_x$ the terms with the most derivatives are
bounded by
$C(|q||\Pi Y_{xxx}|+|\Pi q_{xx}||Y_x|)$.
Use $\inorm{Y_x}\le C\sn{Y_x}1\le C D_Y^{1/2}$
and $\|q\|_{W^{1,\infty}}\le C\sn q2$.
All other terms have at most one derivative of $q$ and at most
two of $Y$, with bounded coefficients. This proves \eqref{Ynon}.
The control of $\Pi Y_{xxx}$ here comes from the second line
of \eqref{phys01} for $w=Y_x$.

Use $G_1=0$ and interpolate in one dimension to get
\begin{align}
 \left|\int_\R(\T Y)\tr\HH\T G\dd\right|
 &\le C\inorm{\T Y}\|G\|_1
 \le C\sn q1 E_Y^{1/4}D_Y^{3/4}\nonumber\\
 &\le\eta D_Y+C_\eta\sn q1^4 E_Y .\label{quartic}
\end{align}
Indeed $\norm{(\T Y)_x}\le D_Y^{1/2}$. Apply \eqref{forcedest}
to \eqref{Yeq} with source $G+G_Y+F_s$, where $G_Y$ is as
in \eqref{diff}. By \eqref{boot}, \eqref{diff} and \eqref{Ynon},
the small multiples of $D_Y$ can be absorbed, giving
\begin{equation}\label{Ydiff}
 E_Y'+cD_Y\le C(m^2T^{-1}+\sn q1^4)E_Y
                 +Cf_s E_Y^{1/2}+Cf_s^2 .
\end{equation}
These calculations are valid at the stated regularity.
Indeed \eqref{Yflux} yields $Y\in C H^2$ and $\Pi Y\in L^2_{\rm loc}H^3$
by $\Pi q_x\in L^2_{\rm loc}H^3$. The equation \eqref{Yeq} holds
in distributions by the chain rule and \eqref{Yflux}, so
Remark~\ref{weak} applies. In particular no fourth derivative of
the specific volume is needed.

Multiplying \eqref{Ydiff} by $T^{1-\vt}$ and using Young's inequality,
we find for $B_Y=T^{1-\vt}E_Y$ that
\begin{equation}\label{By}
 B_Y'+cT^{1-\vt}D_Y\le
 C T^{-\vt}E_Y+C T^{2-\vt} f_s^2+C\sn q1^4 B_Y .
\end{equation}
Here $m^2T^{-\vt}E_Y$ is included in the first term. As
$-1/2+\vt\le-\vt$, \eqref{boot} and \eqref{weighted} imply
\[
 \int_0^t\sn q1^4\,d\tau
 \le M A_0^2\int_0^t T^{-\vt}\sn q1^2\,d\tau\le CM A_0^4 .
\]
It follows from \eqref{Yint} and Gronwall's inequality that
\begin{equation}\label{Yweight}
 B_Y(t)+c\int_0^t T^{1-\vt}D_Y\,d\tau
 \le C A_0^2\exp(C M A_0^4).
\end{equation}

\subsection{Recovery of the pointwise bound}
\begin{proposition}\label{prelim}
Under the assumptions of Theorem~\ref{main} the solution is global
in the stated class and stays in a compact subset of $\mathcal O$.
Moreover, with $\mu=(1-m)/2$,
\begin{equation}\label{rough}
 \sn q3\le CA_0 T^{-1/4+m/2},\qquad \sn Y2\le CA_0 T^{-\mu}.
\end{equation}
\end{proposition}
\begin{proof}
Require $\exp(CM A_0^4)\le2$ for now. Then \eqref{polar},
\eqref{weighted} and \eqref{Yweight} give
\[
 |E_Z'|\le2E_Z^{1/2}E_Y^{1/2}\le C A_0^2 T^{-1/2+\vt}.
\]
Return to \eqref{low}, without the higher energy. Since $m\le A_0$
and $r\le CmT^{-1}$, we obtain
\begin{equation}\label{qlow}
 c\sn q1^2\le cD_Z\le |E_Z'|+Cm^2T^{-1}E_Z+CrE_Z^{1/2}+Cr^2
 \le C A_0^2 T^{-1/2+\vt}.
\end{equation}
This holds almost everywhere and the bound for $q$ holds at every
time by continuity. Since $\cH\le C\cK$, \eqref{damping} gives
\[
 \sn{q(t)}3^2\le C e^{-ct}A_0^2+
 C\int_0^t e^{-c(t-\tau)}(\sn{q(\tau)}1^2+r(\tau)^2)\,d\tau
 \le C_0 A_0^2 T^{-1/2+\vt}.
\]
The last inequality follows by splitting at $t/2$,
uniformly for $0\le\vt\le1/16$. The constant $C_0$ is independent
of $M$. Also
\[
 \inorm Z^2\le2\norm Z\norm q\le C A_0^2 T^{-1/4+\vt},
 \qquad \inorm{\T Z}\le C(\inorm Z+\inorm q).
\]
Choose $M$ larger than $2C_0$ and twice the initial bound constant.
Next choose $\eps_0$ small enough for all earlier restrictions,
including the exponential bound, and for the first bound in
\eqref{boot} to improve to $\eps/2$. This closes \eqref{boot}.
The compact physical range and \eqref{West} allow continuation by
Lemma~\ref{local}. From \eqref{Yweight} and the preceding
convolution estimate, the decay exponents for $\sn q3$ and
$\sn Y2$ are at least $1/4-\vt/2$ and $1/2-\vt/2$, respectively.
This gives \eqref{rough}. We will start with the uniform exponent
$1/4-m/2\ge7/32$ for $q$ and retain the full exponent
$\mu\in[15/32,1/2]$ for $Y$.
\end{proof}

\begin{corollary}\label{aligned}
In fact $T^{1/2-\vt/2}\sn{\ds Z}2\to0$.
\end{corollary}
\begin{proof}
Equation \eqref{Yint} gives $\int_0^\infty B_Y\,dt/T<\infty$.
By \eqref{Yweight} and the quartic estimate, the right side of
\eqref{By} is integrable. The positive variation of the nonnegative
function $B_Y$ is finite, so it has a limit. Since the integral of
$1/T$ diverges, this limit is zero.
\end{proof}

\section{A spatial estimate modulo translation}\label{sec:space}

The estimate for $Y$ in \eqref{rough} gives a faster decay rate
than the one for $q$. To exploit this difference, introduce the
linearized flux in the shock frame,
\[
 \Op u=B(S)u_x+(C_S+sI)u .
\]
Differentiating $\J(S)+sS=\mathrm{const}$ gives $\Op S'=0$.
We solve the spatial equation explicitly to isolate this direction.

\subsection{Triangularization of the stationary flux}
\begin{lemma}\label{inverse}
The kernel of $\Op$ in $H^1$ is $\operatorname{span}\{S'\}$.
If $u\in H^2$ and $\ip u{S'}=0$ in $L^2$, then
\begin{equation}\label{inverseest}
 \sn u2\le C\big(\sn{(\Op u)_1}2+\sn{\Pi\Op u}1\big).
\end{equation}
The constant is independent of the translation of the profile.
\end{lemma}

\begin{proof}
Work in the coordinate $\xi=x-st-\alpha$. Put $f=\Op u$,
$y=u_2$ and $e_1=u_3-ay$. The mass row is $f_1=y-u_1$.
The pressure variation is $(be_1-Pu_1)/V$. Subtracting $a$
times the momentum row from the energy row gives
\begin{equation}\label{fluxrows}
 \begin{aligned}
 f_2&=\frac{y'}{V}+\frac{P+L}{V}u_1-\frac bV e_1-y,\\
 f_3-af_2&=\frac{\gamma}{V}e_1'-(P+L)y-Lu_1-e_1 .
 \end{aligned}
\end{equation}
In the second row of \eqref{fluxrows} the viscous terms include
$a'y/V=-Ly$ and $-\gamma e(S)'u_1/V^2=-Lu_1$.
These terms enter the cancellation below.

Set $h=e_1+Vy/\gamma$. Using $u_1=y-f_1$, $V-a=v_+$ and
$V'=-VL$ in \eqref{fluxrows}, we obtain the triangular system
\begin{equation}\label{triangle}
 \begin{aligned}
 h'-Vh&=\frac V\gamma(Pf_1+v_+ f_2+f_3)=:F_h,\\
 y'-(V/\gamma-P-L)y&=b h+(P+L)f_1+V f_2=:F_y .
 \end{aligned}
\end{equation}
Since $V\ge v_+>0$, any $H^1$ solution of the first equation satisfies
\[
 h(\xi)=-\int_\xi^\infty
        \exp\left(-\int_\xi^\eta V(r)\,dr\right)F_h(\eta)\,d\eta .
\]
The boundary term at $+\infty$ vanishes by boundedness of $h$.
The kernel is bounded by $e^{-v_+(\eta-\xi)}$ for $\eta\ge\xi$,
so $\norm h\le C\norm f$.

By \eqref{ident}, $V/\gamma-P-L=V''/V'$. Hence
\[
 y(\xi)=c_0 V'(\xi)+y^p(\xi),\qquad
 y^p(\xi)=\int_0^\xi\frac{V'(\xi)}{V'(\eta)}F_y(\eta)\,d\eta .
\]
To bound the quotient, let $\delta=v_--v_+$ and
$\kappa_0=(\gamma+1)\delta/(2\gamma)$. Separation of variables
in the profile equation with the prescribed midpoint gives
\[
 V(\xi)=v_++\frac{\delta}{1+e^{\kappa_0\xi}},\qquad
 V'(\xi)=-\frac{\delta\kappa_0}{4}
                \operatorname{sech}^2(\kappa_0\xi/2).
\]
For $\eta$ between $0$ and $\xi$ on either half-line, the absolute
value of the quotient is at most $4e^{-\kappa_0|\xi-\eta|}$.
Young's convolution inequality now gives
$\norm{y^p}\le C\norm{F_y}\le C\norm f$.

Recover $u$ from $u_1=y-f_1$ and $u_3=h+(a-V/\gamma)y$.
Since $e(S)'=-(V/\gamma)V'$, the term $c_0 V'$ in $y$
contributes exactly $c_0S'$ to $u$. This proves the kernel
assertion. Denote the solution for $c_0=0$ by $u^p$.
Using \eqref{triangle} first for the derivatives and then for
the second derivatives gives
\[
 \sn h2+\sn{y^p}2\le C\sn f1,\qquad
 \sn{u^p}2\le C(\sn{f_1}2+\sn{\Pi f}1).
\]
Here the extra derivative of $f_1$ enters only when restoring
$u_1$. Orthogonality fixes $c_0=-\ip{u^p}{S'}/\norm{S'}^2$,
which yields \eqref{inverseest}.
\end{proof}

\subsection{Decay of the orthogonal component}
Define the projection at time $t$ by
\begin{equation}\label{project}
 \omega(t)=\frac{\ip{q(t)}{S'(\cdot-st-\alpha)}}{\norm{S'}^2},
 \qquad z=q-\omega(t)S'(\cdot-st-\alpha).
\end{equation}
The reference phase $\alpha$ remains fixed. We give an estimate
that can be applied again once the decay of $q$ has improved.

\begin{proposition}\label{transverse}
Let $\eta\in\{7/32,1/4\}$ and assume that
$\sn q3\le C_* A_0 T^{-\eta}$ for $t\ge0$, with $C_*$ fixed.
Put $\mu=(1-m)/2$ and $\zeta=\min\{2\eta,\mu\}$. Then, for
sufficiently small data,
\begin{equation}\label{zfast}
 |\omega(t)|\le C A_0 T^{-\eta},\qquad
 |\omega'(t)|\le C A_0 T^{-\mu},\qquad
 \sn z3\le C A_0 T^{-\zeta}.
\end{equation}
In addition,
\begin{equation}\label{zint}
 \int_0^\infty(1+\tau)^{-m}\sn{z(\tau)}1^2\,d\tau\le CA_0^2 .
\end{equation}
The constants may depend on $C_*$ and are uniform in $m$.
The hypothesis for $\eta=7/32$
holds by Proposition~\ref{prelim}.
\end{proposition}

\begin{proof}
The first bound follows from the projection. Since
$\sn z1\le\sn q1+|\omega|\sn{S'}1\le C\sn q1$ and
$\sn q1^2\le D_Z$, estimate \eqref{weighted} gives \eqref{zint}
by letting the upper endpoint tend to infinity. Since $\ds q=Y_x$,
differentiation of the translated pairing gives
\[
 \omega'\norm{S'}^2
 =\ip{q_t}{S'}-s\ip q{S''}=\ip{Y_x}{S'} .
\]
Thus \eqref{rough} proves the second bound. From \eqref{zeq},
$\Op z=\Op q=Y-g$. Keeping the time-dependent factor in the
product estimates of \eqref{sourcek} gives
\begin{equation}\label{tametime}
 \mathfrak g_k(g)\le
 C(\rho+\sn q3)(\sn qk+\sn{\Pi q_x}k)+Cr,\qquad k=2,3 .
\end{equation}
At $k=2$ we have $\sn{\Pi q_x}2\le\sn q3$, whence
$\mathfrak g_2(g)\le C(A_0^2T^{-2\eta}+r)$. In particular the
first component $(Y-g)_1=Y_1+\Res_1$ belongs to $H^2$. No extra
derivative of $q_1$ is needed in \eqref{inverseest}. Thus
Lemma~\ref{inverse}, \eqref{rough} and $r\le CA_0T^{-1}$ give
\[
 \sn z2\le C\big(\sn Y2+\mathfrak g_2(g)\big)
 \le C A_0 T^{-\zeta}.
\]

For the third derivative we use \eqref{dampraw}.
The identity $B(S)S''+C_SS'=-sS'$ gives the exact equation
\[
 z_t=(B(S)z_x+C_S z+g)_x-\omega' S' .
\]
On every finite interval $\Pi z\in L^2 H^4$, $z_t\in L^2 H^2$,
and $z_{1,t}=z_{2,x}-\dx\Res_1-\omega' S'_1\in L^2 H^3$.
These are the regularities needed in the cross terms of
\eqref{dampraw}. For $k=3$ we use \eqref{tametime} almost
everywhere in time. Substituting $\Pi q_x=\Pi z_x+\omega\Pi S''$
and using the bound on $\omega$ gives
\[
 \mathfrak g_3(g)^2
 \le C A_0^2 T^{-2\eta}\cK[z]+C A_0^4 T^{-4\eta}+Cr^2 .
\]
The first term is absorbed for $A_0$ small. The forcing
$-\omega'S'$ has squared $H^3$ norm at most $C A_0^2 T^{-2\mu}$.
Together with the $H^2$ bound this yields
\[
 \cH[z]'+c\cK[z]\le C A_0^2 T^{-2\zeta},
 \qquad 2\zeta=\min\{4\eta,1-m\}.
\]
Since $\cH[z]\le C\cK[z]$ and $\sn{z(0)}3\le CA_0$,
exponential convolution and continuity in $H^3$ give the last
bound in \eqref{zfast} at every time. Splitting the convolution at
$t/2$ makes the constant uniform for $7/16\le\zeta\le1/2$.
\end{proof}

\section{Incoming heat averages}\label{sec:in}
\subsection{The four incoming modes}
Write $\xc(t)=\alpha+st$. A side is indexed by $\sigma=-1,+1$,
also denoted by $-,+$. On that side put
$A_\sigma=A(U_\sigma)$ and $B_\sigma=B(U_\sigma)$.
Choose real right and left eigenvectors $r_{\sigma i},\ell_{\sigma i}$
of $A_\sigma$ in dual bases, with the right vectors normalized
to have first component one. Denote the increasing eigenvalues by
$\lambda_{\sigma i}$, $1\le i\le3$, and set
$\beta_{\sigma i}=\ell_{\sigma i}B_\sigma r_{\sigma i}$.
The change $(u_1,u_2,u_3)\mapsto(u_1,u_2,u_3-a_\sigma u_2)$,
where $a_\sigma$ is the end velocity, conjugates the two matrices to
\[
 \begin{pmatrix}0&-1&0\\-p_\sigma/v_\sigma&0&b/v_\sigma\\
                0&p_\sigma&0\end{pmatrix},
 \qquad v_\sigma^{-1}\diag(0,1,\gamma).
\]
Write $\mathsf C_\sigma$ for this change of coordinates. In the new
coordinates the right column and left row for each of the speeds
$\lambda=\pm c_\sigma$, $c_\sigma^2=\gamma p_\sigma/v_\sigma$, are
\[
 \tu r=(1,-\lambda,-p_\sigma)\tr,\qquad
 \tu\ell=\left(\frac1{2\gamma},-\frac1{2\lambda},
                         -\frac b{2\gamma p_\sigma}\right).
\]
For speed zero they are $(1,0,p_\sigma/b)\tr$ and
$(b/\gamma,0,b/(\gamma p_\sigma))$. Returning to the original
coordinates gives $r=\mathsf C_\sigma^{-1}\tu r$ and $\ell=\tu\ell \mathsf C_\sigma$.
The diffusivities in increasing order of speed are
$\gamma/(2v_\sigma),1/v_\sigma,\gamma/(2v_\sigma)$.
Since $c_-<1<c_+$ and $s=-1$, the incoming pairs are precisely
\[
 \mathcal I=\{(-,1),(-,2),(-,3),(+,1)\},
 \qquad \sigma(s-\lambda_{\sigma i})>0 .
\]
In particular $\ell_{+1}=(1/(2\gamma),1/(2c_+),-b/(2\gamma p_+))$
annihilates $r_2,r_3$. The jump formula following \eqref{decomp} gives
\[
 \ell_{+1}\Delta U=-(v_--v_+)
 \left(\frac{1}{2\gamma}+\frac{1}{2c_+}
             +\frac{bp_-}{2\gamma p_+}\right)<0.
\]

For $t>0$ define
\begin{align}
 \Heat_{\lambda,\beta}(t,x)
  &=(4\pi\beta t)^{-1/2}\exp(-(x-\lambda t)^2/(4\beta t)),\nonumber\\
 H_{\sigma i}(t)
  &=\left[\Heat_{\lambda_{\sigma i},\beta_{\sigma i}}(t)
                       *(\ell_{\sigma i}Z_*)\right](\xc(t)),\label{av}\\
 \wi(t)
  &=\frac{H_{+1}(t)-\displaystyle\sum_{i=1}^3
              (\ell_{+1}r_{-i})H_{-i}(t)}
              {\ell_{+1}\Delta U} .\label{incoming}
\end{align}
In particular,
\[
 |\wi(t)|\le C A_0 t^{-1/4},
 \qquad \norm{\Heat_{\lambda,\beta}(t)}=(8\pi\beta t)^{-1/4}.
\]
We will recover $\omega(t)$ by observing two primitives at the
same point $\xc(t)$. The estimate uses both the pointwise and the
integrated bounds for $z$ in Proposition~\ref{transverse}.

\begin{proposition}[Incoming projection]\label{prop:incoming}
Under the hypotheses of Proposition~\ref{transverse}, put
$\mu=(1-m)/2$, $\zeta=\min\{2\eta,\mu\}$ and
$\chi=2\zeta-1/2$. Then
\begin{equation}\label{omegaasym}
 |\omega(t)-\wi(t)|\le C A_0 T^{-\chi}\qquad(t\ge1).
\end{equation}
The constant can depend on $C_*$ but is uniform in $m$.
\end{proposition}

\subsection{Freezing the translation at the observation time}
Fix $t\ge1$. For $0\le\tau\le t$ write $\xi=y-\xc(\tau)$ and
$\Omega=\omega(t)$. Define, on the whole line,
\begin{equation}\label{frozen}
 \begin{aligned}
 H_\sigma^s(\tau,y)&=S(\xi)-U_\sigma,\qquad
 \widehat Z_\sigma(\tau,y)=Z(\tau,y)-\Omega H_\sigma^s(\tau,y),\\
 \widehat q(\tau,y)&=\partial_y\widehat Z_\sigma(\tau,y)
    =z(\tau,y)+(\omega(\tau)-\Omega)S'(\xi).
 \end{aligned}
\end{equation}
The derivative is the same for both choices of $\sigma$. At the
terminal time we have the exact identities
\begin{equation}\label{jumpcenter}
 \widehat q(t,\cdot)=z(t,\cdot),\qquad
 \widehat Z_+(t,\xc(t))-\widehat Z_-(t,\xc(t))=\Omega\Delta U .
\end{equation}
The identity $\Op S'=0$ implies
\[
 \LL_S H_\sigma^s=B(S)S''+C_SS'=-sS'=\partial_\tau H_\sigma^s .
\]
Thus $\widehat Z_\sigma$ satisfies the same equation
\eqref{zeq} with the original source $g$. Here $\Omega$ is
constant in $\tau$. Using $\omega(\tau)$ in its place would
introduce the source $-\omega'(\tau)H_\sigma^s$, which generally
has a nonzero limit at the opposite end. In end-state coordinates
the equation is
\begin{equation}\label{farsource}
 \begin{aligned}
 \partial_\tau\widehat Z_\sigma
    &= B_\sigma\partial_y^2\widehat Z_\sigma
          -A_\sigma\partial_y\widehat Z_\sigma+\widehat D_\sigma,\\
 \widehat D_\sigma
    &=(B(S)-B_\sigma)\partial_y\widehat q+(C_S+A_\sigma)\widehat q+g .
 \end{aligned}
\end{equation}
We will show for each incoming pair that
\begin{equation}\label{trace}
 |\ell_{\sigma i}\widehat Z_\sigma(t,\xc(t))-H_{\sigma i}(t)|
 \le CA_0\big(T^{-\zeta}+T^{-1/2+m}+T^{1/2-2\zeta}\big).
\end{equation}
In view of $7/16\le\zeta\le\mu\le1/2$, the last power dominates
the other two. The separate powers will identify the role of
\eqref{zint} at the endpoint $m=0$.

\subsection{An adjoint heat kernel identity}
Fix an incoming pair and abbreviate its speed, diffusivity and
left row by $\lambda,\beta,\ell$. Choose a constant row $d$ with
\[
 d(A_\sigma-\lambda I)=\ell(B_\sigma-\beta I),\qquad d r_{\sigma i}=0 .
\]
The right side of the first equation annihilates $r_{\sigma i}$.
The unique solution is
\[
 d=\sum_{k\ne i}\frac{\ell B_\sigma r_{\sigma k}}
                      {\lambda_{\sigma k}-\lambda}\,\ell_{\sigma k}.
\]
Set $h=\ell\widehat Z_\sigma+d\widehat q$. Direct differentiation
of \eqref{farsource} in distributions gives
\[
 (\partial_\tau+\lambda\partial_y-\beta\partial_y^2)h
   =\ell\widehat D_\sigma+d\partial_y\widehat D_\sigma
           +d(B_\sigma-\beta I)\partial_y^2\widehat q .
\]
Indeed the coefficient of $\partial_y\widehat q$ is
$\ell(B_\sigma-\beta I)-d(A_\sigma-\lambda I)=0$.
We use the adjoint formulation to keep the derivative of the
source on the kernel. For $\tau<t$ put
\[
 K(\tau,y)=\Heat_{\lambda,\beta}(t-\tau,\xc(t)-y),\qquad
 \psi=K\ell-K_y d .
\]
Holding $t$ and $\xc(t)$ fixed gives $K_\tau=-\lambda K_y-\beta K_{yy}$.
Consequently
\begin{align*}
 \psi_\tau+\psi_y A_\sigma+\psi_{yy}B_\sigma
 &= K_y\ell(A_\sigma-\lambda I)
   +K_{yy}\big[\ell(B_\sigma-\beta I)-d(A_\sigma-\lambda I)\big]\\
 &\quad -K_{yyy}d(B_\sigma-\beta I)\\
 &=-K_{yyy}d(B_\sigma-\beta I).
\end{align*}
Pairing with $\widehat Z_\sigma$ and moving three derivatives
onto it yields
\[
 \frac{d}{d\tau}\int_\R\psi\widehat Z_\sigma\,dy
 =\int_\R\big[\psi\widehat D_\sigma
                  +K d(B_\sigma-\beta I)\partial_y^2\widehat q\big]\,dy .
\]
Since $\int\psi\widehat Z_\sigma\,dy=\int K h\,dy$, integration gives
\begin{equation}\label{normal}
 \begin{aligned}
 h(t,\xc(t))
 &=\int_\R K(0,y)h(0,y)\,dy\\
 &\quad+\int_0^t\!\!\int_\R
  \big[(K\ell-K_y d)\widehat D_\sigma
       +K d(B_\sigma-\beta I)\partial_y^2\widehat q\big]\,dy\,d\tau .
 \end{aligned}
\end{equation}

We justify the integrations because $\widehat Z_\sigma$ need
not be in $L^2$. First restrict to $\tau\le t-\eps$ and multiply
the test function by $\varphi(y/N)$, where $\varphi$ is smooth,
compactly supported and equal to one on $[-1,1]$. The original
$Z$ belongs to $C H^4$ and $Z_t$ to $C H^2$ on the finite interval.
The functions $H_\sigma^s$ are bounded with bounded derivatives.
Thus the spatial boundary errors tend to zero as $N\to\infty$ by
the uniform Gaussian tails of the kernel and its derivatives for
fixed $t,\eps$. The terminal convolution tends to $h(t,\xc(t))$
as $\eps\downarrow0$, since $h$ is continuous in time in the
supremum norm and uniformly continuous in space. Finally,
$\widehat D_\sigma$ is bounded in $L^\infty$ and
$\partial_y^2\widehat q$ in $L^2$ on the interval. The bounds
$\|K_y\|_1\le C(t-\tau)^{-1/2}$ and
$\norm K\le C(t-\tau)^{-1/4}$ are locally integrable up to $t$.
This proves \eqref{normal}.

\subsection{The source after freezing}
Write $P_\tau=1+\tau$, $w=|z|+|\Pi z_y|$ and $r_+=\max\{r,0\}$
for a real argument $r$. For $c>0$ set
\[
 E_\sigma(\xi)=e^{-c(\sigma\xi)_+},\qquad
 G_j^o(\tau,y)=\exp\left(-c\,\frac{(y-\alpha-\lambda_j\tau)^2}{P_\tau}\right).
\]
The following bound separates the terms concentrated near the
shock from the quadratic term and the outgoing waves.

\begin{lemma}\label{pointD}
For sufficiently small $c>0$ the source in \eqref{farsource} satisfies
\begin{equation}\label{Dloc}
 \begin{aligned}
 |\widehat D_\sigma(\tau,y)|
 &\le C E_\sigma(\xi)
       \big(A_0P_\tau^{-\zeta}+|\omega(\tau)-\Omega|\big)+C w^2\\
 &\quad +CmP_\tau^{-3/2}\mathbf 1_{\{|\xi|\le K_0P_\tau\}}
     +CmP_\tau^{-1/2} w\sum_{j=2,3}G_j^o(\tau,y).
 \end{aligned}
\end{equation}
Moreover,
\begin{equation}\label{wspace}
 \norm w+\inorm w\le CA_0 P_\tau^{-\zeta},\qquad
 \int_0^\infty P_\tau^{-m}\norm{w(\tau)}^2\,d\tau\le CA_0^2 .
\end{equation}
\end{lemma}
\begin{proof}
Estimate \eqref{wspace} follows from \eqref{zfast}, \eqref{zint}
and one-dimensional Sobolev embedding. By \eqref{linop} and
exponential convergence of the profile,
\[
 |B(S)-B_\sigma|+|C_S+A_\sigma|\le CE_\sigma(\xi).
\]
On the opposite half-line the right side is a constant. Since
$B$ has zero first column, \eqref{frozen} and \eqref{wspace}
bound the two linear terms in \eqref{farsource} by the first
term on the right of \eqref{Dloc}.

For $g$ we use the decomposition \eqref{zeq} with $q=Z_x$.
The coefficient perturbation obeys
\[
 |(\LL_W-\LL_S)Z|
 \le C\big(|W-S|+|(W-S)_y|\big)(|q|+|\Pi q_y|).
\]
By \eqref{wloc} and $|q|+|\Pi q_y|\le w+C|\omega|e^{-c|\xi|}$,
this gives at most
\[
 CmP_\tau^{-1/2}\left(A_0e^{-c|\xi|}+w\sum_{j=2,3}G_j^o\right).
\]
Also \eqref{npoint} gives
$|N|\le Cw^2+C|\omega|^2e^{-c|\xi|}$. Here
$|\omega|^2\le CA_0^2P_\tau^{-2\eta}$ and $2\eta\ge\zeta$.
Finally $\inorm{\Res}\le CmP_\tau^{-1}$ by \eqref{rest}.
Combining this with \eqref{rloc} and using
$\min(a,b+d)\le\sqrt{ab}+d$ for nonnegative numbers gives
\[
 |\Res|\le Cm\left(P_\tau^{-1/2}e^{-c|\xi|}
              +P_\tau^{-3/2}\mathbf 1_{\{|\xi|\le K_0P_\tau\}}\right)
\]
after decreasing $c$. Since $m\le A_0$ and $\zeta\le1/2$, the
claimed bound follows.
\end{proof}

\subsection{Estimates along the incoming line}
We now prove \eqref{trace}. It suffices to take $t\ge2$ because
\eqref{weighted}, \eqref{zfast} and the heat kernel bound following
\eqref{incoming} control $1\le t\le2$. Put $u=t-\tau$ and let
\[
 b_u=\xc(t)-\lambda u,\qquad
 \sigma(b_u-\xc(\tau))=\nu u,\qquad \nu=\sigma(s-\lambda)>0 .
\]
For $k=0,1,2$ and some $M_0>0$,
\begin{equation}\label{kern}
 |\partial_y^k K(\tau,y)|\le C u^{-k/2} K_u(y),\qquad
 K_u(y)=u^{-1/2}\exp\left(-\frac{|y-b_u|^2}{M_0u}\right).
\end{equation}
In particular $\|K_u\|_1\le C$, $\norm{K_u}\le Cu^{-1/4}$ and
$\inorm{K_u}\le Cu^{-1/2}$. Splitting at $\sigma\xi=\nu u/2$ gives
\begin{equation}\label{localkernel}
 \int_\R K_u(y)E_\sigma(\xi)\,dy
 \le C\big(e^{-c\nu u/2}+e^{-\nu^2 u/C}\big)\le Ce^{-c' u}.
\end{equation}
The Gaussian tail controls the entire region $\sigma\xi\le\nu u/2$,
including the opposite half-line.

\smallskip
\noindent\emph{Initial and terminal terms.}
In \eqref{normal} we have
\[
 h(0,y)=\ell Z_*(y)+\ell(Z_0-Z_*)(y)+d\partial_y Z_0(y)
         -\Omega\big(\ell H_\sigma^s(0,y)+d S'(y-\alpha)\big).
\]
The first term gives $H_{\sigma i}(t)$. By the proof of
Proposition~\ref{residual}, $\|Z_0-Z_*\|_1\le Cm$, so the second
term contributes at most $Cm t^{-1/2}$. Integrating by parts in
the third gives $CA_0t^{-3/4}$ by $\norm{Z_0}\le CA_0$ and
$\norm{K_y(0)}\le Ct^{-3/4}$. The last term contributes at most
$CA_0e^{-ct}$ by \eqref{localkernel} with $u=t$.
At the terminal point $|d\widehat q(t,\xc(t))|\le CA_0T^{-\zeta}$
by \eqref{jumpcenter} and \eqref{zfast}.

\smallskip
\noindent\emph{Terms localized by the incoming kernel.}
The first term of \eqref{Dloc} contributes at most
\[
 C\int_0^t(1+u^{-1/2})e^{-cu}
     \big(A_0P_\tau^{-\zeta}+|\omega(\tau)-\Omega|\big)\,d\tau.
\]
For $\tau\le t/2$ the exponential gives $O(A_0e^{-c't})$.
For $\tau\ge t/2$ we use
\begin{equation}\label{omegaincrement}
 |\omega(\tau)-\Omega|\le\int_\tau^t|\omega'(r)|\,dr
                         \le CA_0uT^{-\mu}.
\end{equation}
Since $\mu\ge\zeta$, the integral is bounded by $CA_0T^{-\zeta}$.
The same argument covers the term
$(\omega(\tau)-\Omega)S'''$ in $\partial_y^2\widehat q$, with
all derivatives left on the profile.

\smallskip
\noindent\emph{The second derivative of $z$.}
For $0<u\le1$ use $\norm{z_{yy}}\le CA_0P_\tau^{-\zeta}$ and
the $L^2$ norm of $K$. For $u>1$ integrate twice by parts
and use the $L^2$ norm of $K_{yy}$. This gives
\[
 C A_0\int_0^t
 \left(\mathbf 1_{\{u\le1\}}u^{-1/4}
       +\mathbf 1_{\{u>1\}}u^{-5/4}\right)P_\tau^{-\zeta}\,d\tau
 \le C A_0 T^{-\zeta}.
\]
Indeed the portion with $\tau\le t/2$ is bounded by
$CA_0 T^{-5/4}T^{1-\zeta}$. On the rest of the interval
$P_\tau$ is comparable to $T$ and the piecewise kernel is
integrable in $u$.

\smallskip
\noindent\emph{The quadratic source and the endpoint $m=0$.}
For $\tau\le t/2$ we have $\inorm K+\inorm{K_y}\le CT^{-1/2}$.
Using the integral estimate in \eqref{wspace} gives
\begin{equation}\label{earlyquad}
 \begin{aligned}
 \int_0^{t/2}\!\!\int_\R (|K|+|K_y|)w^2\,dy\,d\tau
 &\le CT^{-1/2}\int_0^{t/2}\norm{w(\tau)}^2\,d\tau\\
 &\le CT^{-1/2+m}\int_0^{t/2}P_\tau^{-m}\norm{w(\tau)}^2\,d\tau\\
 &\le CA_0^2 T^{-1/2+m}.
 \end{aligned}
\end{equation}
For $\tau\ge t/2$ we use the pointwise-in-time part of
\eqref{wspace}. Both $\inorm{w^2}$ and $\|w^2\|_1$ are at most
$CA_0^2 T^{-2\zeta}$. For $u\le1$ pair the former with
$\|K\|_1+\|K_y\|_1\le C(1+u^{-1/2})$. For $u>1$ pair the latter
with $\inorm K+\inorm{K_y}\le C(u^{-1/2}+u^{-1})$. Thus
\begin{equation}\label{latequad}
 \int_{t/2}^t\!\!\int_\R (|K|+|K_y|)w^2\,dy\,d\tau
 \le CA_0^2 T^{-2\zeta}\int_0^{t/2}u^{-1/2}\,du
 \le CA_0^2 T^{1/2-2\zeta}.
\end{equation}
At $m=0$ and $\zeta=1/2$, using only the pointwise bound on
the first half would cost $T^{-1/2}\int_0^{t/2}P_\tau^{-1}\,d\tau$.
The dissipation in \eqref{earlyquad} removes this logarithm without
a constant singular at $m=0$.

\smallskip
\noindent\emph{The long part of the residual.}
Take $0<\delta_0\le\min\{1/4,\nu/(8K_0)\}$. For
$\tau\le\delta_0 t$ and large $t$, one has $K_0P_\tau\le\nu u/2$.
The integral of $K_u$ over $|\xi|\le K_0P_\tau$ is then at most
$Ce^{-ct}$. For $\tau\ge\delta_0t$ use $P_\tau\ge\delta_0 T$
and $\|K_u\|_1\le C$. The total contribution is at most
\[
 Cm e^{-ct}+CmT^{-3/2}\int_0^t (1+u^{-1/2})\,d\tau
 \le Cm T^{-1/2}.
\]
The constants can be increased on bounded intervals of $t\ge1$.

\smallskip
\noindent\emph{Interaction with the outgoing waves.}
Multiplying Gaussians and integrating in $y$ gives
\begin{align*}
 \int_\R K_u(y)G_j^o(\tau,y)\,dy
 &\le C \sqrt{P_\tau/T}\exp(-c' D_j(\tau)^2/T),\\
 D_j(\tau)&=b_u-\alpha-\lambda_j\tau
           =(s-\lambda)t+(\lambda-\lambda_j)\tau ,
\end{align*}
since $P_\tau+u=T$. Decrease $\delta_0$ so that
$\delta_0|\lambda-\lambda_j|\le\nu/2$. For $\tau\le\delta_0t$,
$|D_j|\ge\nu t/2$. If $\lambda=\lambda_j$ this separation persists
throughout. Otherwise, changing variables to $D_j/\sqrt T$ bounds
the time integral of the Gaussian by $C\sqrt T/|\lambda-\lambda_j|$.
For the differentiated kernel we can drop the Gaussian and
integrate $u^{-1/2}$ at a cost of $2\sqrt t$ on the late interval.
By \eqref{wspace} and $P_\tau\ge\delta_0 T$ there, the last term
in \eqref{Dloc} contributes at most
\[
 Cm A_0\big(e^{-ct}+T^{-1/2-\zeta}\sqrt T\big)
 \le Cm A_0 T^{-\zeta}.
\]
This accounts for all terms of \eqref{normal} and proves \eqref{trace}.

\subsection{Recovery of the projection at the shock center}
\begin{proof}[Proof of Proposition~\ref{prop:incoming}]
We have $\chi=2\zeta-1/2\le\min\{\zeta,1/2-m\}$.
By \eqref{trace} the three left traces determine
$\widehat Z_-(t,\xc(t))$ in the left eigenbasis, and the single
right trace gives its counterpart in the row $\ell_{+1}$. More
precisely,
\begin{align*}
 \widehat Z_-(t,\xc(t))
   &=\sum_{i=1}^3r_{-i}H_{-i}(t)+O(A_0T^{-\chi}),\\
 \ell_{+1}\widehat Z_+(t,\xc(t))&=H_{+1}(t)+O(A_0T^{-\chi}).
\end{align*}
Applying $\ell_{+1}$ to \eqref{jumpcenter} now gives
\[
 \omega(t)\ell_{+1}\Delta U
  = H_{+1}(t)-\sum_{i=1}^3(\ell_{+1}r_{-i})H_{-i}(t)
      +O(A_0T^{-\chi}).
\]
Division by $\ell_{+1}\Delta U$ proves \eqref{omegaasym}.
\end{proof}

\section{Asymptotic profile and sharpness}\label{sec:limits}

\subsection{Two applications of the incoming estimate}
Both applications use the same coefficient $\wi$ in \eqref{incoming}.
The first fixes the decay rate of $q$, and the second improves
the error in the expansion.

\begin{proof}[Proof of \eqref{expanded}]
By \eqref{rough} we can take $\eta=7/32$ in
Proposition~\ref{transverse}. Since $\mu\ge15/32$,
$\zeta=7/16$ and $\sn z3\le CA_0 T^{-7/16}$.
Proposition~\ref{prop:incoming} gives $\chi=3/8$. Thus
\begin{equation}\label{firststep}
 \sn{q-\wi S'}3\le\sn z3+|\omega-\wi|\sn{S'}3
                   \le CA_0T^{-3/8}\qquad(t\ge1).
\end{equation}
The $L^2$ heat kernel estimate following \eqref{incoming} and the
projection formula \eqref{project} yield
\begin{equation}\label{fullq}
 \sn q3+|\omega|\le CA_0 T^{-1/4}\qquad(t\ge0),
\end{equation}
where we used \eqref{rough} for $0\le t\le1$.

Fix the constant in \eqref{fullq} and, if necessary, decrease
$\eps_0$ for the second application of
Proposition~\ref{transverse}, now with $\eta=1/4$. We have
\[
 \zeta=\min\{1/2,\mu\}=(1-m)/2,\qquad
 \sn z3\le CA_0T^{-(1-m)/2}.
\]
The early and late quadratic contributions in \eqref{earlyquad}
and \eqref{latequad} now have the same power, since
$1/2-2\zeta=-1/2+m$. Applying Proposition~\ref{prop:incoming}
again and using $\zeta\ge 1/2-m$ gives
\begin{equation}\label{secondstep}
 |\omega-\wi|+\sn{q-\wi S'}3\le CA_0T^{-1/2+m}\qquad(t\ge1).
\end{equation}
In particular the bound holds with exponent $1/2$ when $m=0$.
In this case \eqref{zint} is unweighted.

Finally, \eqref{thetaest}, \eqref{coeff} and \eqref{W} give
\[
 \sn{W-S_\alpha-\Ho}3\le C(mT^{-3/4}+m^2T^{-1/2}).
\]
The gradient corrections are $O(mT^{-3/4})$, the quadratic and
Gaussian corrections on the outgoing waves are $O(m^2T^{-3/4})$,
and the shock correction is $O(m^2T^{-1/2})$. Adding this
difference to $q-\wi S'$ proves \eqref{expanded}.
\end{proof}

\subsection{Limits for a fixed datum}
\begin{proof}[Proof of Theorem~\ref{main}]
Existence and uniqueness follow from Proposition~\ref{prelim} and
Lemma~\ref{local}. Applying \eqref{fullq} and \eqref{West} to
$U-S_\alpha=q+(W-S_\alpha)$ proves \eqref{rate}.

For each fixed $Z_*\in L^2$, approximate it in $L^2$ by a
compactly supported smooth function. The latter contributes
$O(t^{-1/2})$ to each heat average in \eqref{av} by the supremum
bound for the kernel. After multiplication by $t^{1/4}$, the error
is bounded uniformly in the observation point by a constant times
the $L^2$ approximation error. It follows that
$T^{1/4}\wi(t)\to0$. Together with \eqref{expanded}, this proves
\eqref{little}. The $L^p$ assertions follow by Sobolev embedding.

Finally the two outgoing speeds are distinct. Their Gaussian bounds
give an exponentially small cross term and
\[
 T^{1/2}\norm{\Ho}^2
     =\sum_{j=2,3}|r_j|^2 I_j(0)+o(1),\qquad
 \sn{(\Ho)_x}2\le Cm T^{-3/4}.
\]
Thus \eqref{little} gives both limits in \eqref{exact}. For small
$m_j$, $I_j(0)\sime m_j^2$ by the Gaussian formula and the continuous
nonzero Gaussian limit of $\Theta_3(0)/m_3$ as $m_3\to0$.
This proves the two-sided comparison for $\mathcal M$.
\end{proof}

\subsection{A single datum excluding every faster algebraic rate}
\begin{proof}[Proof of \eqref{nofaster}, completing Theorem~\ref{sharp}]
We construct a single datum with $\alpha=m_2=m_3=0$. Let
$\nu_+=s-\lambda_{+1}>0$. Fix a nonnegative nonzero
$\phi\in C_c^\infty(-1,1)$, set $t_n=2^{n^2}$ and choose $n_0$
so large that the following packets have pairwise disjoint supports
in the positive half-line. Set
\begin{equation}\label{packets}
 Z_*(x)=\eps r_{+1}\sum_{n\ge n_0}
      \frac{t_n^{-1/4}}{n}
      \phi\left(\frac{x-\nu_+ t_n}{\sqrt{t_n}}\right),
 \qquad U_0=S+\dx Z_*.
\end{equation}
For derivative order $k=0,\ldots,4$, the squared $L^2$ norms of the
summands including the vector prefactor are bounded by
$C\eps^2 n^{-2}t_n^{-k}$. Also
$\|\dx Z_*\|_1\le C\eps\sum n^{-1}t_n^{-1/4}<\infty$.
Each differentiated packet has zero integral, so the data select
the asserted phase and masses by \eqref{decomp} and $A_0\le C\eps$.
Taking $\eps>0$ small ensures the physical bounds.

The center in the initial variable of the right incoming heat
average at $t_n$ is exactly $\nu_+t_n$. Since $\ell_{+1}r_{+1}=1$
and $\phi\ge0$, retaining only the $n$-th packet gives
\[
 H_{+1}(t_n)\ge
 \frac{\eps t_n^{-1/4}}{n}
 \int_\R\frac{e^{-y^2/(4\beta_{+1})}}{\sqrt{4\pi\beta_{+1}}}
          \phi(y)\,dy .
\]
All three left averages have centers $(s-\lambda_{-i})t_n<0$.
By Cauchy--Schwarz on the positive half-line they are
$O(\eps e^{-c t_n})$. Thus
$|\wi(t_n)|\ge c\eps t_n^{-1/4}/n$ for large $n$. Here $\Ho=0$.
Since $m=0$, the error in \eqref{expanded} is at most
$C\eps t_n^{-1/2}$. Its ratio to $|\wi(t_n)|\norm{S'}$ is bounded
by $C n t_n^{-1/4}\to0$. Hence the reverse triangle inequality gives
\[
 \norm{U(t_n)-S_\alpha(t_n)}
 \ge c'\eps t_n^{-1/4}/n .
\]
Now $t_n^\eta/n\to\infty$ for every $\eta>0$. This proves
\eqref{nofaster} and completes the proof.
\end{proof}

\appendix
\section{The linear multiplier and an exact check}\label{app:cert}
We record the multiplier of \cite{CXZ} in our notation. The numerical
data in Table~\ref{tab:coefs} are those of that work. We give a
second way to verify the polynomial signs, using interval subdivision.
The nonlinear estimates only require the two uniform quadratic
inequalities below.

\subsection{Differential identity}
Let $\mathsf P=(\mathbf e_1,\mathbf e_3)$ consist of the first and
third coordinate columns. Write $\sym X=(X+X\tr)/2$,
$\skw X=(X-X\tr)/2$, and let $K=\skw(\MM\AAa)=(k_{ij})$. Set
\[
 \mathsf T_K=\begin{pmatrix}
 0&k_{13}\\-2k_{12}&2k_{23}\\-k_{13}&0
 \end{pmatrix},\qquad
 \mathsf S_K=\frac12\begin{pmatrix}
 0&-k_{12}'&0\\-k_{12}'&0&k_{23}'\\0&k_{23}'&0
 \end{pmatrix}.
\]
For symmetric $\HH,\MM$ and skew $\JJ$ with
$\MM_{12}=\MM_{23}=0$, form the blocks
\begin{align*}
 Q_{00}&=\sym(\HH\RR)-\tfrac12(\sym(\HH\AAa))'
           -\tfrac12\HH'+\tfrac12\sym(\JJ'\RR),\\
 Q_{01}&=(\HH\BB)'+\skw(\HH\AAa)+(\RR')\tr\MM-\RR\tr\JJ
             +\tfrac12\JJ'(\AAa+I),\\
 Q_{02}&=-\tfrac12\JJ'\BB\mathsf P,\\
 Q_{11}&=\sym(\HH\BB)+\sym(\MM(\AAa'+\RR))
          -\tfrac12(\sym(\MM\AAa))'-\tfrac12\MM'
          +\sym(\JJ\AAa)+\mathsf S_K,\\
 Q_{12}&=(\MM'-\JJ)\BB\mathsf P+\mathsf T_K,\qquad
 Q_{22}=\mathsf P\tr\sym(\MM\BB)\mathsf P .
\end{align*}
Define
\[
 \mathbb E=\begin{pmatrix}\HH&-\JJ/2\\\JJ/2&\MM\end{pmatrix},
 \qquad
 \mathbb Q=\begin{pmatrix}
 Q_{00}&Q_{01}/2&Q_{02}/2\\
 Q_{01}\tr/2&Q_{11}&Q_{12}/2\\
 Q_{02}\tr/2&Q_{12}\tr/2&Q_{22}
 \end{pmatrix}.
\]
For \eqref{heq} with $g=0$ put
$\mathfrak z=(h\tr,h_x\tr,(\mathsf P\tr h_{xx})\tr)\tr$. Then
\begin{equation}\label{matrixid}
 E_L[h]'+\int_\R \mathfrak z\tr\mathbb Q \mathfrak z\dd=0.
\end{equation}
To see this, differentiate \eqref{EL}, using $\HH_t=\HH'$ and
likewise for $\MM,\JJ$. Testing the undifferentiated equation
supplies $\sym(\HH\RR)-(\sym(\HH\AAa))'/2-\HH'/2$,
$(\HH\BB)'+\skw(\HH\AAa)$ and $\sym(\HH\BB)$ in the $00,01,11$
blocks. For the differentiated equation use
\begin{align*}
 \int h_x\tr\MM(\BB h_{xx})_x\dd
   &=-\int\big(h_{xx}\tr\MM\BB h_{xx}+h_x\tr\MM'\BB h_{xx}\big)\dd,\\
 \int h_x\tr K h_{xx}\dd
   &=\int\big(h_x\tr\mathsf T_K\mathsf P\tr h_{xx}
                      +h_x\tr\mathsf S_K h_x\big)\dd .
\end{align*}
The second identity follows by moving one derivative off $h_{2,xx}$.
The second row and column of $\MM\BB$ vanish by compatibility.
Finally the time derivative of the mixed term equals
\[
 \int\left(-h_t\tr\JJ h_x+\tfrac12 h\tr\JJ' h_t
                           -\tfrac12 h\tr\JJ'h_x\right)\dd .
\]
Substitution of $h_t$ from \eqref{heq} gives all the displayed
$\JJ$ contributions, including the term $\JJ'/2$ in $Q_{01}$.

\subsection{Specification of the coefficients}
Let $T_k(\cos\omega)=\cos(k\omega)$ and $z=3V-2$.
For an upper triangular array $d=(d_{k,ij})$, let $[d]_{\rm s}$
be the symmetric matrix with upper entries $\sum_{k=0}^{10}
d_{k,ij}T_k(z)$. Use $[d]_{\rm a}$ for the skew matrix specified
by strict upper entries. Put $K_{12}^0=\mathbf e_1\mathbf e_2\tr-
\mathbf e_2\mathbf e_1\tr$ and set
\begin{align*}
 H_0&=\begin{pmatrix}
 \Sig&0&1\\0&\gamma V&0\\1&0&(\gamma+1)/\Sig
 \end{pmatrix},\qquad
 \tu H=H_0+[h]_{\rm s},\qquad \MM=\tfrac2{25}H_0+[m]_{\rm s},\\
 \JJ&=\frac{2\gamma V}{25}\left(2P+bL-
              \frac{(\gamma+1)P^2}{2\Sig}\right)K_{12}^0+[j]_{\rm a}.
\end{align*}
Here $h,m,j$ in brackets refer only to Table~\ref{tab:coefs}.
Let $\HH=\tu H+\Delta$, where $\Delta$ is affine in $V$ and
symmetric. At each endpoint prescribe its only possibly nonzero
upper entries by
\begin{align*}
 \Delta_{11}&=\Sig\tu H_{13}-\tu H_{11},\qquad
 \Delta_{12}=-\tu H_{12},\\
 \Delta_{22}&=V(\Sig\tu H_{33}-\tu H_{13})-\tu H_{22}.
\end{align*}
Direct multiplication gives $\skw(\HH\AAa)=0$ at the endpoints.
All three multipliers are smooth with first derivatives $O(L)$.
\begin{table}[p]
\centering\small
\caption{Integer coefficients of the multiplier in \cite{CXZ}.
Each displayed entry is $10^9$ times the coefficient of $T_k(3V-2)$.
The omitted entries of $m$ vanish identically.}\label{tab:coefs}
\setlength{\tabcolsep}{4.5pt}
\renewcommand{\arraystretch}{1.12}
\begin{tabular}{rrrrrrr}
\toprule
$k$ & $10^9 h_{k,11}$ & $10^9 h_{k,12}$ & $10^9 h_{k,13}$ & $10^9 h_{k,22}$ & $10^9 h_{k,23}$ & $10^9 h_{k,33}$\\
\midrule
% BEGIN h
0 & 0 & -1 & -853625219 & 0 & 93000997 & -5419578008\\
1 & 0 & 0 & 251119738 & 0 & 222865106 & -4491664707\\
2 & 60571229 & 550152 & 187818161 & 590957395 & 218284012 & -1449212857\\
3 & -16126401 & -3384077 & 137609439 & 414899879 & 165531038 & 175491718\\
4 & 2841551 & -6822320 & 91974087 & 249790124 & 103037580 & 679433423\\
5 & -1488424 & -6837305 & 58970116 & 124956153 & 54782674 & 676308095\\
6 & -600020 & -5231959 & 33613113 & 50280455 & 23654268 & 463261612\\
7 & -214692 & -2469714 & 17365889 & 15968889 & 7674249 & 245755938\\
8 & -605270 & -1001195 & 7615031 & 4568644 & 842888 & 99766208\\
9 & 142213 & -68499 & 3498425 & 1663061 & -413251 & 30154707\\
10 & -544115 & -110569 & 550821 & 490737 & -349592 & 5031146\\
% END h
\bottomrule
\end{tabular}\par\medskip
\begin{tabular}{rrrrr}
\toprule
$k$ & $10^9 m_{k,11}$ & $10^9 m_{k,13}$ & $10^9 m_{k,22}$ & $10^9 m_{k,33}$\\
\midrule
% BEGIN m
0 & 150919018 & 13527024 & 5398636161 & 3367160536\\
1 & 373645047 & 198283285 & 10107247726 & 6325735302\\
2 & 279150627 & 248865556 & 8389862063 & 4901451280\\
3 & 208582722 & 221304900 & 6251660803 & 3421492211\\
4 & 147952868 & 178427469 & 4222648931 & 2293960117\\
5 & 104162221 & 126045023 & 2533993541 & 1457200674\\
6 & 57916628 & 74043264 & 1306660719 & 866241981\\
7 & 37129389 & 41489356 & 549894353 & 467147059\\
8 & 13471077 & 15723885 & 165967812 & 204923660\\
9 & 6982266 & 8015975 & 29388658 & 66956664\\
10 & 1016420 & 3139437 & -434043 & 17036455\\
% END m
\bottomrule
\end{tabular}\par\medskip
\begin{tabular}{rrrr}
\toprule
$k$ & $10^9 j_{k,12}$ & $10^9 j_{k,13}$ & $10^9 j_{k,23}$\\
\midrule
% BEGIN j
0 & -14016867 & 49150757 & 2560663342\\
1 & 82875170 & 103054080 & 4770391876\\
2 & 83740140 & 91110389 & 3984036672\\
3 & 74654161 & 53371653 & 2992443728\\
4 & 74481882 & 21528994 & 2006468963\\
5 & 60489888 & 5725853 & 1179955356\\
6 & 49042690 & -1290130 & 584323724\\
7 & 32324953 & -3038217 & 229109420\\
8 & 19082444 & -1494990 & 61137674\\
9 & 6929341 & -17447 & 7911583\\
10 & 1578589 & -376252 & -289780\\
% END j
\bottomrule
\end{tabular}\par\medskip
\end{table}

\subsection{Verification of positivity}
At $(\gamma,C_B)=(2,199/100)$ one has
\[
 L=\frac{g(V)}{200V},\quad g(V)=-150V^2+199V-50,\qquad
 \Sig=\frac{w(V)}{200V},\quad w(V)=-550V^2+597V-50.
\]
The two roots of $g$ lie in
$I=[6734/20000,19799/20000]$. The polynomials $V,w(V)$ are
positive there, the latter by concavity and the endpoint values.
The correction $\Delta$ is rational because each prescribed entry is
reduced modulo $g$ to its affine remainder, using
$V^{-1}=(199-150V)/50$ modulo $g$. The $H_0$ terms in the
correction cancel identically.

We verify the following bounds on $[v_+,v_-]$.
\begin{equation}\label{margins}
 \mathbb E\ge10^{-6}I_6,\qquad
 \mathbb Q\ge10^{-3}\diag(LI_3,I_3,I_2).
\end{equation}
Subtract the indicated lower bounds. For the second matrix divide
its first three rows by $L$ before taking leading minors. This
scales the minor of order $k$ by $L^{-\min(k,3)}$, positive
in the interior. All divisions cancel exactly, since the entries
of the top block row vanish at both roots of $g$. In the resulting
rational functions the denominators are positive constants times
powers of $V,w$. The sign check is summarized below. The counts
in the last column are the numbers of subintervals passing the test
for each of the indicated minors.
\[
\begin{array}{c|l|l|c}
 &\deg(\text{numerator})&\deg(\text{denominator})&\text{count}\\\hline
 \mathbb E&11,21,33,48,62,74&1,1,3,8,12,14&64\\
 \mathbb Q&19,38,53,74,91,110,127,142&7,14,19,27,33,41,47,53&64
\end{array}
\]
Here is a reproducible integer procedure for the table. Use
$\dx=-g(V)\partial_V/200$ in the blocks. Clear positive denominators
row by row. Expand the determinant on the last row, caching the
subdeterminant with the first $|J|$ rows and column set $J$.
Cancel common powers of $V,w$. For each resulting numerator
$p(v)=\sum_{j=0}^n p_jv^j$ and $i=0,\ldots,63$, put
\[
 D=64\cdot20000,\qquad A_i=64\cdot6734+13065i,\qquad B_i=A_i+13065.
\]
Starting with $Y=p_n$, $U=1$, repeat for $j=n-1,\dots,0$ in
descending order
\[
 U\gets D(1+y)U,\qquad Y\gets (A_i+B_i y)Y+p_j U .
\]
In all cases the $n+1$ coefficients of $Y$ are positive. Since
$Y=D^n(1+y)^n p((A_i+B_i y)/(D(1+y)))$, this proves positivity
on $[A_i/D,B_i/D]$, including the right endpoint by the leading
coefficient. This is a polynomial sign test on the whole interval.
The supplementary program \texttt{verify\_becker.js} implements the
recursion from the integer data in the \LaTeX{} source.
Sylvester's criterion on the interior and continuity prove
\eqref{margins}.

The program also checks two identities at the central parameters.
It reconstructs \eqref{linop} from the conservative system and
checks \eqref{heq} by composition. A constant velocity boost permits
$a=V$ in this test since $f_3-af_2$ is invariant under the boost.
For \eqref{matrixid} it substitutes the evolution of $h$ into the
left side and writes the integrand as
$\sum_{i,j}(\dx^i h)\tr C_{ij}\dx^j h$, with $C_{ij}=C_{ji}\tr$
after symmetrization. It verifies that all coefficients of
$\sum_{i,j}(-\dx)^i\circ C_{ij}\dx^j$ vanish by the product rule.

A second implementation, \texttt{audit\_matrices.js}, shares the
matrix assembly and replaces the determinant and sign calculations.
After clearing positive denominators, the sum of the maximal row
degrees gives an upper bound $N$ on the determinant degree. Integer
elimination at $0,\ldots,N$ and forward differences recover the
polynomial. On each successively bisected interval rescale to
$[-1,1]$ and test whether the constant term exceeds the sum of
absolute values of all higher coefficients. This gives certificates
on 126 terminal intervals in total for the six energy minors and
389 for the eight dissipation minors. The supplementary program
\texttt{audit\_transform.js} checks \eqref{heq} with $g=0$ by
symbolic differentiation with $\gamma$ left free.

\subsection{Independent reconstruction}
We also recover the dissipation from the time derivative of
\eqref{EL} using the program \texttt{Becker\_Energy\_Rebuild.js}.
Writing $T_h=\BB h_{xx}-\AAa h_x-\RR h$, it starts with
\begin{align*}
 -E_L'=\int_\R\big\{&
 [-h\tr\HH-\tfrac12 h\tr\JJ'
    +h_x\tr(\MM'-\JJ)+h_{xx}\tr\MM]T_h\\
 &-\tfrac12 h\tr\HH' h-\tfrac12 h_x\tr\MM' h_x
       +\tfrac12 h\tr\JJ' h_x\big\}\dd .
\end{align*}
It retains all nine components of $(h,h_x,h_{xx})$ through the
integrations by parts, checks that the row and column of $h_{2,xx}$
vanish, and compares all 64 remaining entries with the blocks in
\eqref{matrixid}.

After clearing the positive denominators, the program computes
the leading minors by fraction-free elimination over the integer
polynomials. For each resulting polynomial $p$ of degree $n$ write
\[
 20000^n p\left(\frac{6734+13065t}{20000}\right)
    =\sum_{j=0}^n q_j t^j,\qquad 0\le t\le1 .
\]
The Bernstein coefficients multiplied by $n!$ are
$b_k=\sum_{j=0}^k q_j k!(n-j)!/(k-j)!$. Their strict positivity
is sufficient because the Bernstein basis functions are nonnegative
and sum to one. Whenever the test is inconclusive, the program
bisects the interval by the de Casteljau recurrence, multiplying
the two new coefficient arrays by $2^n$ to keep integer entries.
The test succeeds on a total of 18 terminal intervals for the
energy minors and 20 for the dissipation minors.

The file \texttt{Becker\_Sections\_6\_8\_Check.js} checks the
algebra of \eqref{triangle}, the characteristic projections,
the frozen translation in \eqref{frozen}--\eqref{jumpcenter},
and the adjoint cancellation leading to \eqref{normal}. It also
checks the affine exponents in \eqref{firststep}--\eqref{secondstep}
on $0\le m\le 1/16$. The time integrals themselves are estimated
in Section~\ref{sec:in}.

\subsection{Extension to nearby profiles}

For nearby parameters take
$V=(v_-+v_+)/2+(v_--v_+)\tau/2$, $-1\le\tau\le1$. Then
\[
 L=(1-\tau^2)\frac{(\gamma+1)(v_--v_+)^2}{8\gamma V}.
\]
All entries of the top block row of $\mathbb Q$ are smooth and
vanish at $\tau=\pm1$ for every nearby parameter. Thus their
quotients by $L$ extend continuously in both parameters and $\tau$.
For $\Lambda=\diag(\sqrt L I_3,I_3,I_2)$ the matrix
$\Lambda^{-1}\mathbb Q\Lambda^{-1}$ extends continuously to the
closed interval. Compactness preserves half of both margins in
\eqref{margins} after decreasing $\eps_B$. This proves the
homogeneous input used in Section~\ref{sec:forced}.

\medskip
\noindent\textbf{Acknowledgments and AI Disclosure.} The research of Lin Chang was supported in part by the National Natural Science Foundation of China (Grant No. 12401272) and the Natural Science Foundation of Hebei Province (Grant No.A2024109005). The research of Guiqiong Gong was partially supported by the National Natural Science Foundation of China (Grant No. 12201519) and the Natural Science Foundation of Sichuan Province (Grant No. 2025ZNSFSC0068).The first author thanks Feimin Huang, Yi Wang and Yong Wang for helpful suggestions during a visit to the  Academy of Mathematics and Systems Science, Beijing, in May 2026, and gratefully acknowledges the Institute's hospitality. The authors had helpful discussions with AI during the preparation and revision of this manuscript. The authors take full personal responsibility for the correctness of all mathematical proofs, derivations, and results presented in this paper.

\end{document}